\RequirePackage{fix-cm}
\documentclass[11pt,reqno]{amsart}
\usepackage[margin=1in]{geometry}
\usepackage{amsmath,amssymb,amsthm,mathtools,booktabs,graphicx,tikz}
\usetikzlibrary{arrows.meta,calc}
\usepackage[bookmarksnumbered]{hyperref}
\hypersetup{pdftitle={Extending Mason's Conjecture to Polymatroids},
  pdfauthor={Qilin Hou and Warut Thawinrak}}
\definecolor{edge}{HTML}{215873}
\definecolor{point}{HTML}{AD410F}
\definecolor{gridline}{HTML}{94AAB4}
\newtheorem{theorem}{Theorem}
\newtheorem{corollary}{Corollary}
\newtheorem{lemma}{Lemma}[section]

\theoremstyle{definition}
\newtheorem{definition}[lemma]{Definition}
\newtheorem{example}[lemma]{Example}
\newtheorem{remark}[lemma]{Remark}

\newcommand{\Z}{\mathbb{Z}}
\newcommand{\R}{\mathbb{R}}
\newcommand{\1}{\mathbf{1}}

\newcommand{\cT}{\mathcal{T}}
\newcommand{\supp}{\operatorname{supp}}

\title[Extending Mason's Conjecture to Polymatroids]
{Extending Mason's Conjecture to Polymatroids}

\author{Qilin Hou}
\address[Qilin Hou]{Department of Mathematics,
Southern University of Science and Technology,
Shenzhen, China. E-mail: \textnormal{\ttfamily
\href{mailto:houql2023@mail.sustech.edu.cn}
{houql2023@mail.sustech.edu.cn}}}

\author{Warut Thawinrak}
\address[Warut Thawinrak]{Beijing International Center
for Mathematical Research, Peking University,
Beijing, China. E-mail: \textnormal{\ttfamily
\href{mailto:warutthawinrak@gmail.com}
{warutthawinrak@gmail.com}}}

\date{}

\begin{document}

\begin{abstract}
The second author extended the strong Mason conjecture for matroids to integral polymatroids in his recent work. Specifically, he introduced the support enumerator of an integral polymatroid as the polynomial $c_0 + c_1 t + \cdots$, where $c_k$ counts the lattice points in the polymatroid with exactly $k$ positive coordinates, and conjectured that these coefficients form an ultra log-concave sequence. In this paper, we resolve this conjecture in full. More strongly, we associate a homogeneous polynomial to every integral polymatroid and prove that it is Lorentzian. Specializing this homogeneous polynomial recovers the support enumerator and establishes the ultra log-concavity of its coefficients.

\end{abstract}

\maketitle

\section{Introduction}

Let $E$ be a finite set of cardinality $n \ge 0$, and write $2^E$ for the set of all subsets of $E$. An integral \emph{polymatroid} on the ground set $E$ is a polytope in $\R^E_{\ge 0}$
of the form
\begin{equation}\label{eq:def-polymatroid}
  P(f) := \left\{ \mathbf{x} = (x_i)_{i \in E} \in \R_{\ge 0}^E : \mathbf{x}(A) \le f(A)
  \text{ for all } A \subseteq E \right\}
\end{equation}
for some \emph{rank function} $f : 2^E \to \Z_{\ge 0}$ (see Definition~\ref{def:polymatroid}),
where we write $\mathbf{x}(A) := \sum_{i \in A} x_i$. For any lattice point $\mathbf{x}
\in \Z^E$, its \emph{support} is the set $\supp(\mathbf{x}) := \{i \in E : x_i \neq 0\}$. The \emph{support enumerator} of $P(f)$, introduced in \cite{DLHTW26, Tha26},
is the polynomial
\[
  F_f(t) := \sum_{k=0}^n c_k t^k \text{ where } c_k := \#\{\mathbf{x} \in P(f) \cap \Z^E :
  |\supp(\mathbf{x})| = k\}.
\]
Thus, the support enumerator of $P(f) \subset \R^E_{\ge 0}$ is a polynomial of degree at most $n = |E|$ that records the distribution of the support sizes of the lattice points in $P(f).$ These polynomials arise naturally in our joint work with Dai, Liu and Wang~\cite{DLHTW26} on the lattice-point enumeration of Minkowski sums of cross polytopes. There, we showed that the support enumerators of Minkowski sums of simplices coincide with the $h^*$-polynomials of certain root polytopes~\cite[Theorem~1.2]{DLHTW26}, and hence with the interior polynomials of hypergraphs~\cite{KalmanPostnikov2017}. The second author further gave an alternative description of this subfamily of support enumerators in terms of perfect matchings~\cite[Theorem~2]{Tha26}, connecting them to the theory of bimatroids~\cite{Kung1978,RohrleUlirsch2026}. We refer the reader to~\cite{Tha26} for a more comprehensive discussion of these polynomials and their connections to several other combinatorial objects.

When $P(f)$ is the independence polytope of a \emph{matroid}, $c_k$ counts the independent sets of size $k$. The strong Mason conjecture~\cite{Mas72}, formulated in 1972 and proved via several approaches in~\cite{ALOV24, ArdilaMantillaEtAl2026, BH20, ChanPak2024}, asserts that the sequence $(c_0,\dots,c_n)$ is \emph{ultra log-concave}, i.e., for every $1 \le k \le n-1$,
\[
  \left(\frac{c_k}{\binom{n}{k}}\right)^2
  \ge \frac{c_{k-1}}{\binom{n}{k-1}} \cdot \frac{c_{k+1}}{\binom{n}{k+1}}.
\]
Mason~\cite{Mas72} also proposed two successively weaker conjectures for these numbers. The weakest one, which is a consequence of the other stronger conjectures, asserts that the sequence $(c_0, \dots, c_n)$ is  \emph{log-concave}, i.e., $c_k^2 \geq c_{k+1}c_{k-1}$ for all $1 \leq k \le n-1$. These conjectures form part of a broader study of log-concavity and unimodality in enumerative combinatorics~\cite{Stanley89}. Using the Hodge theory of matroids, Adiprasito, Huh, and Katz~\cite{AHK18} established this weakest conjecture. We note that the sequence $(c_0, \dots, c_n)$ also has \emph{no internal zeros} ($c_j \neq 0$ whenever $0 \le i < j < k \le n$ and $c_i c_k \neq 0$) and is \emph{unimodal} ($c_0 \le \cdots \le c_j \ge \cdots \ge c_n$ for some $0 \le j \le n$).

 Extending the strong Mason conjecture, the second author conjectured~\cite[Conjecture~1.2]{Tha26} that the same ultra log-concavity holds for the support enumerator of every integral polymatroid, and verified it for the polymatroids that are Minkowski sums of simplices~\cite[Theorem~1]{Tha26}. This conjecture is the primary motivation for the present work.


For brevity, we call a lattice point with all strictly positive coordinates a \emph{positive lattice point}. Given a rank function $f:2^E \to \Z_{\ge 0}$, we write
\[
W(f):=\#\bigl(P(f)\cap\Z_{\ge 1}^E\bigr)
\]
for the number of positive lattice points in $P(f)$, i.e., the lattice
points with support $E$. For every nonempty subset $S \subset E$, we denote
by $f|_S$ the restriction of $f$ to $2^S$. Note that $f|_S$ is again a rank
function, and hence defines an integral polymatroid $P(f|_S)$. Deleting the
zero coordinates gives a bijection between the lattice points of support $S$
in $P(f)$ and the positive lattice points in $P(f|_S)$. Hence, by setting
\[
 W(f|_S):=\#\bigl(P(f|_S)\cap\Z_{\ge 1}^S\bigr)
 \qquad \text{ and } \qquad W(f|_\emptyset):=1,
\]
it follows that $c_k=\sum_{|S|=k}W(f|_S)$ for all $0 \le k \le n$. We define the multivariate polynomial
\begin{equation*}
  H_f(t, \mathbf{z}) := \sum_{S \subseteq E} W(f|_S)\, t^{|S|} \prod_{i \notin S} z_i.
\end{equation*}
Thus, $H_f(t, \mathbf{z})$ is a homogeneous polynomial of degree $n$ in $n+1$ variables
$(t, \mathbf{z}) = (t, (z_i)_{i \in E})$. The support enumerator $F_f$ is recovered by setting $\mathbf{z} = \mathbf{1}_E:= (1,\dots, 1) \in \Z^E$ in $H_f(t, \mathbf{z})$, i.e., $F_f(t) = H_f(t,\mathbf{1}_E)$. The main result of our paper is stated in the following theorem.

\begin{theorem}\label{thm:main}
Let $f : 2^E \to \Z_{\ge 0}$ be the rank function of an integral polymatroid on an
$n$-element set $E$. Then the polynomial 
\begin{equation}\label{eq:Hf}
  H_f(t, \mathbf{z}) := \sum_{S \subseteq E} W(f|_S)\, t^{|S|} \prod_{i \notin S} z_i
\end{equation}
is Lorentzian.
\end{theorem}

As a consequence, we obtain the following resolution of the second author's conjecture.

\begin{corollary}\label{cor:conj12}
Let $P(f) \subseteq \R_{\ge 0}^n$ be an integral polymatroid with support enumerator
$F_f(t) = \sum_{k=0}^n c_k t^k$. Then, the sequence $(c_0, c_1, \dots, c_n)$ has no
internal zeros and satisfies
\[
  \left(\frac{c_k}{\binom{n}{k}}\right)^2 \ge \frac{c_{k-1}}{\binom{n}{k-1}} \cdot
  \frac{c_{k+1}}{\binom{n}{k+1}}
\]
for all $1 \le k \le n-1$. In particular, $(c_0, c_1, \dots, c_n)$ is log-concave and unimodal.
\end{corollary}

In the matroid case, Theorem~\ref{thm:main} follows from
Br\"and\'en and Huh's result on the multivariate Tutte polynomial
\cite{BH20}. Indeed, for a matroid $\mathcal{M}$ with dual rank function $r^*$,
the Lorentzian polynomials
\[
 \sum_{A\subseteq E}q^{r^*(E)-r^*(A)}t^{n-|A|}
       \prod_{i\in A}z_i\qquad(0<q\le1)
\]
converge as $q \to 0^+$ to the sum over spanning sets of the dual.
Their complements are exactly the independent sets of $\mathcal{M}$. Thus, the
limit gives \eqref{eq:Hf}.

\section{Preliminaries}\label{sec:prelim}

\subsection{Integral polymatroids and matroids}

We first recall some basic definitions and properties of integral polymatroids and their relation to matroids. The polyhedral theory of polymatroids originates in the work of Edmonds~\cite{Edm70}. For a more comprehensive treatment of matroids, polymatroids, and submodular functions, we refer the reader to~\cite[Chapter~18]{Wel76},~\cite{Fuj05}, and~\cite{HerzogHibi2024}.

\begin{definition}\label{def:polymatroid}
Let $E$ be a finite set. A function $f : 2^E \to \Z_{\ge 0}$ is the \emph{rank function}
of an integral polymatroid on $E$ if it has the following properties.
\begin{enumerate}
  \item \emph{(Normalized)} $f(\emptyset) = 0$.
  \item \emph{(Nondecreasing)} $f(A) \le f(B)$ whenever $A \subseteq B \subseteq E$.
  \item \emph{(Submodular)} $f(A) + f(B) \ge f(A \cup B) + f(A \cap B)$ for all $A, B \subseteq E$.
\end{enumerate}
\end{definition}

The adjective \emph{integral} is used to emphasize the fact that the polymatroid $P(f)$ defined in \eqref{eq:def-polymatroid} is in deed an \emph{integral} (or \emph{lattice}) polytope, i.e., every vertex of $P(f)$ is a lattice point. We note that polymatroids are characterized by their rank functions. By Edmonds' greedy algorithm~\cite{Edm70,Fuj05}, the rank function $f$ is uniquely determined by $P(f)$, and vice versa. We therefore identify $P(f)$ with its rank function $f$ whenever no confusion arises. We note that some authors use the term polymatroid to refer to the rank function $f$ itself rather than to the associated polytope $P(f)$. Under this convention, $P(f)$ is usually referred to as the \emph{independence polytope} of $f$.

For $\mathbf{x} = (x_i)_{i \in E}$ and $\mathbf{y} = (y_i)_{i \in E} \in \R^E_{\geq 0},$ we write $\mathbf{y} \leq \mathbf{x}$ if $y_i \leq x_i$ for all $i \in E.$ For any $S\subseteq E$, let $\1_S\in\{0,1\}^E$ denote the \emph{indicator vector} of $S$, defined by $(\1_S)_i=1$ if $i\in S$ and $(\1_S)_i=0$ otherwise. 

\begin{remark}[Downward closure property]\label{rem:down-closed-polymatroid}
It is easy to see from our definition of polymatroid that if $\mathbf{x} \in P(f)$, then $\mathbf{y} \in P(f)$ for all $\mathbf{y} \in \R^E_{\geq 0}$ such that $\mathbf{y} \leq \mathbf{x}$. In particular, if $\mathbf{x}$ is a lattice point in $P(f)$ with support $S = \supp(\mathbf{x})$, then $P(f)$ must also contain $\mathbf{1}_{S'}$ for all $S'\subseteq S$. 
\end{remark}

If a rank function $f:2^E \to \Z_{\ge 0}$ additionally satisfies $f(A) \leq |A|$ for all $A \in 2^E$, then $P(f)$ is contained in the unit cube $[0,1]^E$ in $\R^E$. In this case, we call the set $\mathcal{M} := \{S \subseteq E : \mathbf{1}_S \in P(f)\}$ a \emph{matroid} on the ground set $E$, and call $P(f)$ the \emph{independence polytope} of $\mathcal{M}$. An element of $\mathcal{M}$ is called an \emph{independent set}. It can be shown that a subset $S \subseteq E$ is an independent set of $\mathcal{M}$ if and only if $f(S) = |S|$. Given any integral polymatroid $P(f) \subset \R^E_{\ge 0}$, the intersection $P(f)\cap [0,1]^E$ is the independence polytope of some matroid. We call a matroid arising this way the \emph{induced matroid} of $P(f).$

The following two standard operations on rank functions \cite{Fuj05,Wel76} will be frequently used.
\begin{itemize}
  \item \emph{Restriction.} For $S \subseteq E$, the restriction $f|_S : 2^S \to \Z_{\ge
  0}$ is defined by $(f|_S)(A) := f(A)$ for $A \subseteq S$.
  \item \emph{Contraction.} For $A \subseteq E$, the contraction $f/A : 2^{E \setminus
  A} \to \Z_{\ge 0}$ is defined by $(f/A)(B) := f(A \cup B) - f(A)$ for $B \subseteq E
  \setminus A$.
\end{itemize}
Both $f|_S$ and $f/A$ are again rank functions of integral polymatroids. Indeed, for
$f/A$, normalization and nonnegativity follow from $f(A) \le f(A \cup B)$, monotonicity
follows from monotonicity of $f$, and submodularity follows directly from applying the
submodularity of $f$ to $A \cup B$ and $A \cup C$. Moreover, contractions are
associative, so $(f/A)/B = f/(A \cup B)$ for disjoint $A, B \subseteq E$.

Several arguments in this paper rely on the following elementary property of
\emph{supermodular functions}, i.e., functions $g : 2^E \to \R$ satisfying $g(A) + g(B) \le g(A \cup
B) + g(A \cap B)$ for all $A, B \subseteq E$.

\begin{lemma}[Maximizers of a supermodular function]\label{lem:supermod-max}
Let $g : 2^E \to \R$ be supermodular, and let $\mathcal{C} :=
\operatorname*{arg\,max}_{A \subseteq E} g(A)$. Then $\mathcal{C}$ is closed under
unions and intersections. In particular, $\mathcal{C}$ has a unique inclusion-minimal
element $A_* = \bigcap_{A \in \mathcal{C}} A$.
\end{lemma}

\begin{proof}
Let $M := \max_{A \subseteq E} g(A)$. If $A, B \in \mathcal{C}$, then supermodularity gives
\[
  2M = g(A) + g(B) \le g(A \cup B) + g(A \cap B) \le M + M = 2M,
\]
forcing $g(A \cup B) = g(A \cap B) = M$, so $A \cup B, A \cap B \in \mathcal{C}$. Since
$\mathcal{C}$ is finite and nonempty, its intersection $A_*$ lies in $\mathcal{C}$ and
is its unique inclusion-minimal element.
\end{proof}

\subsection{The Lorentzian criterion}

A finite nonempty set $J \subseteq \Z_{\ge 0}^m$ is called \emph{M-convex} if for every
$\boldsymbol{\alpha}, \boldsymbol{\beta} \in J$ and every $i \in [m]$ with $\alpha_i >
\beta_i$, there exists $j \in [m]$ such that $\alpha_j < \beta_j$ and
$\boldsymbol{\alpha} - \mathbf{e}_i + \mathbf{e}_j \in J$, where $\mathbf{e}_1, \dots,
\mathbf{e}_m$ denote the standard basis vectors of $\R^m$. Equivalently, $J$ is M-convex
if and only if $J$ is the set of lattice points in the \emph{base polytope}
\[
  B(\rho) := \left\{ \mathbf{x} \in \R_{\ge 0}^m : \mathbf{x}(A) \le \rho(A) \text{ for
  all } A \subseteq [m], \text{ and } \mathbf{x}([m]) = \rho([m]) \right\}
\]
of some rank function $\rho : 2^{[m]} \to \Z_{\ge 0}$ (see, e.g.,~\cite{Fuj05,Mur03,BH20}).

For a homogeneous polynomial $H \in \R[w_1, \dots, w_m]$ of degree $d$ with nonnegative
coefficients, let $\supp(H) \subseteq \Z_{\ge 0}^m$ denote the set of exponent vectors
of monomials appearing with nonzero coefficient in $H$. Lorentzian polynomials were introduced by Br\"and\'en and Huh~\cite{BH20} as a class of homogeneous polynomials with nonnegative coefficients exhibiting strong log-concavity properties. We adopt the convention that the zero polynomial
is Lorentzian. The following lemma characterizes Lorentzian polynomials.

\begin{lemma}[{\cite[Theorem~2.25]{BH20}}]\label{lem:BH-criterion}
Let $H \in \R[w_1, \dots, w_m]$ be a nonzero homogeneous polynomial of degree $d \ge 2$ with
nonnegative coefficients. Then $H$ is Lorentzian if and only if both conditions below
hold.
\begin{enumerate}
  \item\label{itm:M-convex} $\supp(H)$ is M-convex.
  \item\label{itm:Hessian} The Hessian of each partial derivative of order $d-2$
  has at most one positive eigenvalue.
\end{enumerate}
Every homogeneous polynomial of degree $d \le 1$ with nonnegative
coefficients is Lorentzian.
\end{lemma}

For a homogeneous polynomial  $H(\mathbf{w})$ of degree $d \ge 2$, taking $d - 2$ partial derivatives always produces the zero polynomial or a homogeneous \emph{quadratic} polynomial
\[
  q(\mathbf{w}) := \partial_1^{\alpha_1} \cdots \partial_m^{\alpha_m} H(\mathbf{w}) = \sum_{i=1}^m a_{ii} w_i^2 + \sum_{1 \le i < j \le m} a_{ij} w_i w_j.
\]
Its $m \times m$ Hessian matrix $\nabla^2 q$ has entries $(\nabla^2 q)_{i,j} = \frac{\partial^2 q}{\partial w_i \partial w_j}$, which are \emph{real constants}: $2a_{ii}$ on the diagonal and $a_{ij}$ off the diagonal. Thus $\nabla^2 q$ is a constant real symmetric matrix, and condition~(\ref{itm:Hessian}) of Lemma~\ref{lem:BH-criterion} asks that it have at most one positive eigenvalue for every choice of $\boldsymbol{\alpha}$.

The following lemma records two important properties of Lorentzian polynomials.

\begin{lemma}[{\cite[Theorem~2.10 and Example~2.26]{BH20}}]\label{lem:BH-props}
\leavevmode
\begin{enumerate}
  \item\label{itm:Lorentzian-preservation} If $H(\mathbf{w})$ is Lorentzian in $\mathbf{w} = (w_1, \dots, w_m)$ and $A$ is
  an $m \times k$ matrix with nonnegative real entries, then $H(A \mathbf{v})$ is
  Lorentzian in $\mathbf{v} = (v_1, \dots, v_k)^\top$.
  \item\label{itm:Lorentzian-degree-2} Let $K(t,s)=\sum_{k=0}^d c_k t^k s^{d-k}$, with $c_k\ge0$.
  Then $K$ is Lorentzian if and only if its coefficient sequence has
  no internal zeros and satisfies
  \[
    \left(\frac{c_k}{\binom{d}{k}}\right)^2 \ge \frac{c_{k-1}}{\binom{d}{k-1}} \cdot
    \frac{c_{k+1}}{\binom{d}{k+1}} \qquad (1 \le k \le d-1).
  \]
\end{enumerate}
\end{lemma}

Since showing that a polynomial is Lorentzian involves showing the existence of at most one positive eigenvalue of a certain matrix (Lemma~\ref{lem:BH-criterion}), we provide the following two lemmas concerning the number of positive eigenvalues.

\begin{lemma}[Signature criterion via hyperplanes]\label{lem:signature}
Let $M$ be a real symmetric $N \times N$ matrix, with associated symmetric bilinear form
$\Phi(\mathbf{u}, \mathbf{v}) := \mathbf{u}^\top M \mathbf{v}$ and quadratic form
$\Phi(\mathbf{v}) := \Phi(\mathbf{v}, \mathbf{v})$.
\begin{enumerate}
  \item\label{itm:codim-1-eigenvalue} $M$ has at most one positive eigenvalue if and only if there exists a subspace
  $H \subseteq \R^N$ of codimension at most $1$ such that $\Phi(\mathbf{v}) \le 0$ for
  all $\mathbf{v} \in H$.
  \item\label{itm:linear-functional-eigenvalue} In particular, if there exist a constant $c \ge 0$ and a linear functional $\ell
  : \R^N \to \R$ such that $\Phi(\mathbf{v}) \le c\,\ell(\mathbf{v})^2$ for all
  $\mathbf{v} \in \R^N$, then $M$ has at most one positive eigenvalue.
  \item\label{itm:eigenvalue-orthogonal-complement} Conversely, if $M$ has at most one positive eigenvalue and $\Phi(\mathbf{r}) >
  0$ for some $\mathbf{r} \in \R^N$, then $\Phi$ is nonpositive on the $M$-orthogonal
  complement $\{\mathbf{v} \in \R^N : \Phi(\mathbf{v}, \mathbf{r}) = 0\}$. Equivalently,
  \[
    \Phi(\mathbf{v}) \le \frac{\Phi(\mathbf{v}, \mathbf{r})^2}{\Phi(\mathbf{r})} \qquad
    \text{for all } \mathbf{v} \in \R^N.
  \]
\end{enumerate}
\end{lemma}

\begin{proof}
By the Spectral Theorem \cite[Theorem~4.1.5]{HJ13}, $\R^N$ has an orthonormal basis of
eigenvectors of $M$. Let $V_+$ be the span of eigenvectors with strictly positive
eigenvalues, and $V_{\le 0}$ the span of eigenvectors with nonpositive eigenvalues.

(1) If $\dim V_+ \le 1$, then $H := V_{\le 0}$ has codimension $\dim V_+ \le 1$ and
$\Phi(\mathbf{v}) \le 0$ on $H$. Conversely, suppose $\Phi \le 0$ on a subspace $H$ of
codimension at most $1$. If $\dim V_+ \ge 2$, then $\dim(V_+ \cap H) \ge \dim V_+ - 1
\ge 1$, so there exists a nonzero $\mathbf{v} \in V_+ \cap H$. This yields $0 <
\Phi(\mathbf{v}) \le 0$, a contradiction.

(2) The assumed bound gives $\Phi\le0$ on $\ker\ell$, so (1) applies.

(3) Suppose $M$ has at most one positive eigenvalue and $\Phi(\mathbf{r}) > 0$. If
some $\mathbf{u}$ with $\Phi(\mathbf{u}, \mathbf{r}) = 0$ satisfied $\Phi(\mathbf{u}) >
0$, then for any $(a, b) \neq (0, 0)$ we would have $\Phi(a\mathbf{r} + b\mathbf{u}) =
a^2\Phi(\mathbf{r}) + b^2\Phi(\mathbf{u}) > 0$, so $\Phi$ would be positive definite on
the $2$-dimensional subspace $\operatorname{span}\{\mathbf{r}, \mathbf{u}\}$,
contradicting (1). For any $\mathbf{v} \in \R^N$, the vector $\mathbf{u} := \mathbf{v} -
\frac{\Phi(\mathbf{v}, \mathbf{r})}{\Phi(\mathbf{r})}\mathbf{r}$ satisfies
$\Phi(\mathbf{u}, \mathbf{r}) = 0$, hence
\[
  0 \ge \Phi(\mathbf{u}) = \Phi(\mathbf{v}) - \frac{\Phi(\mathbf{v},
  \mathbf{r})^2}{\Phi(\mathbf{r})}. \qedhere
\]
\end{proof}

The next lemma follows from Sylvester's Law of Inertia
(see, e.g.,~\cite[Section~7.6]{Meyer2000}).

\begin{lemma}\label{lem:pull-back-eigenvalues}
Let $M$ be a real symmetric $N\times N$ matrix,
and let $A$ be a real $N\times N'$ matrix.
Then, the number of positive eigenvalues of $A^TMA$ is at most the number of positive eigenvalues of $M$.
\end{lemma}

\section{M-convexity and partial derivatives}\label{sec:M-convexity}

By Br\"and\'en and Huh's characterization of Lorentzian polynomials (Lemma~\ref{lem:BH-criterion}), proving Theorem~\ref{thm:main} for $n\ge2$ reduces to showing that: (1) the set $\supp(H_f)$ is M-convex, and (2) every order-$(n-2)$ partial derivative of $H_f$ has a Hessian matrix with at most one positive eigenvalue. The following lemma establishes the M-convexity of $\supp(H_f) \subseteq \Z_{\ge 0}^{E \cup \{0\}}$ (where coordinate $0$ corresponds to $t$).

\begin{lemma}\label{lem:m-convex}
For every rank function $f : 2^E \to \Z_{\ge 0}$, the
set $\supp(H_f) \subseteq \Z_{\ge 0}^{E \cup \{0\}}$ is M-convex.
\end{lemma}

\begin{proof} To establish the M-convexity of $\supp(H_f)$, we show that $\supp(H_f)$ is the set of lattice points in a base polytope. Let $\mathcal{M} := \{S \subseteq E : \1_S \in P(f)\cap [0,1]^E\}$. Since $P(f)\cap [0,1]^E$ is the independence polytope of a matroid, the set $\mathcal{M}$ is a matroid (the induced matroid of $P(f)$). By the downward closure property of $P(f)$ (Remark~\ref{rem:down-closed-polymatroid}), $W(f|_S)
> 0$ if and only if $S \in \mathcal{M}$.

Let $r : 2^E \to \Z_{\ge 0}$ be the rank function of the matroid $\mathcal{M}$. Adjoin a new
element $0$ (corresponding to $t$) and define $\rho : 2^{E \cup \{0\}} \to \Z_{\ge 0}$
by
\[
  \rho(A) := |A|, \qquad \rho(A \cup \{0\}) := |A| + r(E \setminus A) \qquad (A \subseteq E).
\]

The function $\rho$ is normalized and nondecreasing, since deleting
one element decreases the matroid rank by at most one. For two sets
avoiding $0$, submodularity holds with equality. For two sets
containing $0$, it follows from submodularity of $r$ on their
complements in $E$. For $A\cup\{0\}$ and $B$ with $A,B\subseteq E$,
it reduces to $r(E\setminus A)\ge r(E\setminus(A\cup B))$.
Thus $\rho$ is a rank function with $\rho(E\cup \{0\}) = |E|$.

Every lattice point $\mathbf{x}$ of the base polytope $B(\rho) \subset \R^{E\cup \{0\}}$ satisfies $\sum_{i \in E\cup \{0\}}x_i = |E|$ and $x_i\in\{0,1\}$ for $i\in E$.
Let $S=\{i\in E:x_i=0\}$. The total sum forces $x_0=|S|$. Thus
\[|A\setminus S|+|S| = \sum_{i \in A\cup \{0\}}x_i \le \rho(A\cup \{0\}) = |A|+r(E\setminus A)
 \quad\Longleftrightarrow\quad |S\cap(E\setminus A)|\le r(E\setminus A).
\]
We claim that this inequality holds for every $A\subseteq E$ if and only if $S$ is an independent set of $\mathcal{M}$. Indeed, if $S$ is an independent set of $\mathcal{M}$, then $S\cap(E\setminus A)$ is a subset of $S$ and hence is also an independent set. Consequently, for every $A\subseteq E$, the monotonicity of $r$ gives
\[
 |S\cap(E\setminus A)|
 = r\bigl(S\cap(E\setminus A)\bigr)
 \le r(E\setminus A).
\]
Conversely, taking $A=E\setminus S$ in the inequalities above gives
$|S|\le r(S)$. Since $r(S) \leq |S|$ for all $S \subseteq E,$ it follows that $r(S)=|S|$. Hence, $S$ is an independent set of $\mathcal{M}$ as claimed. As a consequence, we have
$B(\rho)\cap\Z^{E\cup\{0\}}=\supp(H_f)$. Therefore, $\supp(H_f)$ is M-convex.
\end{proof}

Having established the M-convexity of $\supp(H_f)$, it remains to show that every partial derivative of $H_f$ of order $n-2$ has a Hessian matrix with at most one positive eigenvalue. This turns out to be the most technical part of the paper, requiring a deeper understanding of the underlying construction of integral polymatroids. We devote the remainder of this paper primarily to establishing this property. Before proceeding, we present the following two examples to help the reader gain a better understanding of the polynomial $H_f$ and its associated Hessian matrices.

\begin{example}[A truncated cube]\label{ex:running-intro}
Let $E=\{1,2,3\}$ and $f(A)=\min\{2|A|,4\}$. It is striaght forward to check that $f$ is indeed a rank function. Thus, the polymatroid $P(f)$ is the set of all $\mathbf{x} \in \R^3_{\ge 0}$ satisfying
\begin{align*}
  x_i &\leq f(\{i\}) = 2 \text{ for all } 1 \le i \le 3,\\
  x_i + x_j &\le f(\{i,j\}) = 4 \text{ for all } 1 \le i < j \le 3, \text{ and }\\
  x_1 + x_2 + x_3 &\le f(E) = 4.
\end{align*}
Thus
\[
 P(f)=\{\mathbf{x}\in[0,2]^3:x_1+x_2+x_3\le4\}
\]
is the polytope obtained by cutting the cube $[0,2]^3$ by the plane $x_1+x_2+x_3=4$, as illustrated
in Figure~\ref{fig:Pf-and-its-restrictions}. There are four positive lattice points in $P(f)$ (the red dots in $P(f)$ shown in Figure~\ref{fig:Pf-and-its-restrictions}). Thus, $W(f) = 4.$ By the symmetry of $P(f)$, we have $W(f|_{\{1,2\}}) = W(f|_{\{2,3\}}) = W(f|_{\{1,3\}})$, and $W(f|_{\{1\}}) = W(f|_{\{2\}}) = W(f|_{\{3\}})$. The restricted polymatroids $P(f|_{\{1,2\}}) = [0,2]^2$ and $P(f|_{\{1\}}) = [0,2]$ have 4 and 2 positive lattice points, respectively. Thus, $W(f|_{\{1,2\}}) = W(f|_{\{2,3\}}) = W(f|_{\{1,3\}}) = 4$, $W(f|_{\{1\}}) = W(f|_{\{2\}}) = W(f|_{\{3\}}) = 2$, and $W(f|_\emptyset) = 1$. Hence
\begin{align*}
 H_f(t,\mathbf z)&=z_1z_2z_3+2t(z_1z_2+z_1z_3+z_2z_3)                       +4t^2(z_1+z_2+z_3)+4t^3,\\
F_f(t)&= H_f(t,(1,1,1))=1+6t+12t^2+4t^3.
\end{align*}
\end{example}

\newcommand{\cutcube}{%
\begin{tikzpicture}[x={(-.62cm,-.40cm)},y={(.94cm,-.10cm)},
 z={(0cm,.96cm)},>=Stealth,font=\small,line join=round]
 \coordinate (O) at (0,0,0);
 \coordinate (A) at (2,0,0);
 \coordinate (B) at (0,2,0);
 \coordinate (C) at (0,0,2);
 \coordinate (AB) at (2,2,0);
 \coordinate (AC) at (2,0,2);
 \coordinate (BC) at (0,2,2);
 \fill[edge!14] (A)--(AB)--(AC)--cycle;
 \fill[edge!7] (B)--(AB)--(BC)--cycle;
 \fill[edge!23] (C)--(AC)--(BC)--cycle;
 \fill[point!9] (AB)--(AC)--(BC)--cycle;
 \draw[edge,thick] (A)--(AB)--(B)--(BC)--(C)--(AC)--cycle
                    (AB)--(AC)--(BC)--cycle;
 \draw[edge,densely dashed,thin] (O)--(A) (O)--(B) (O)--(C);
 \draw[->] (A)--(2.5,0,0) node[left] {$x_1$};
 \draw[->] (B)--(0,2.48,0) node[right] {$x_2$};
 \draw[->] (C)--(0,0,2.38) node[above] {$x_3$};
 \foreach \i/\j/\k in {1/1/1,2/1/1,1/2/1,1/1/2}
   \fill[point,draw=white,line width=.45pt] (\i,\j,\k) circle (2.55pt);
 \node at (.30cm,-1.66cm) {$P(f)$};
\end{tikzpicture}}
\newcommand{\sliceplot}[2]{%
\begin{tikzpicture}[x=1.06cm,y=1.06cm,>=Stealth,font=\small]
  \ifcase#1
    \def\outline{(0,0)--(2,0)--(2,2)--(0,2)--cycle}
  \or
    \def\outline{(0,0)--(2,0)--(2,1)--(1,2)--(0,2)--cycle}
  \or
    \def\outline{(0,0)--(2,0)--(0,2)--cycle}
  \fi
  \fill[edge!9] \outline;
  \draw[gridline!60,very thin,step=1.06cm] (0,0) grid (2,2);
  \draw[edge,thick] \outline;
  \draw[->] (-.13,0)--(2.48,0) node[right] {$x_1$};
  \draw[->] (0,-.13)--(0,2.42) node[above] {$x_2$};
  \node[below left] at (0,0) {$0$};
  \foreach \k in {1,2} {
    \node[below=1pt] at (\k,0) {$\k$};
    \node[left=1pt] at (0,\k) {$\k$};
  }
  \foreach \i in {0,1,2} {
    \foreach \j in {0,1,2} {
      \ifnum\numexpr\i+\j+#1\relax<5
        \ifnum\numexpr\i*\j\relax>0
           \fill[point] (\i,\j) circle (2.45pt);
        \else
           \fill[edge] (\i,\j) circle (1.8pt);
        \fi
      \else
        \draw[gridline,fill=white] (\i,\j) circle (1.8pt);
      \fi
    }
  }
  \node at (1.05,-.73) {$#2$};
\end{tikzpicture}}


\begin{figure}[htbp]
\centering
\resizebox{.93\linewidth}{!}{%
  \cutcube\hspace{1.5em}%
  \sliceplot{0}{P(f|_{\{1,2\}})}\hspace{1.5em}%
  \begin{tikzpicture}[
    x=1.06cm,
    y=1.06cm,
    >=Stealth,
    font=\small
  ]
    \draw[->] (-.13,1)--(2.48,1)
        node[right] {$x_1$};

    \draw[edge,very thick] (0,1)--(2,1);

    \fill[edge] (0,1) circle (1.8pt);

    \foreach \k in {1,2}
      \fill[point] (\k,1) circle (2.45pt);

    \foreach \k in {0,1,2}
      \node[below=1pt] at (\k,1) {$\k$};

    \node at (1.05,-.73) {$P(f|_{\{1\}})$};
  \end{tikzpicture}%
}
\caption{The truncated cube $P(f)$ and its restrictions
$P(f|_{\{1,2\}})$ and $P(f|_{\{1\}})$.}
\label{fig:Pf-and-its-restrictions}
\end{figure}
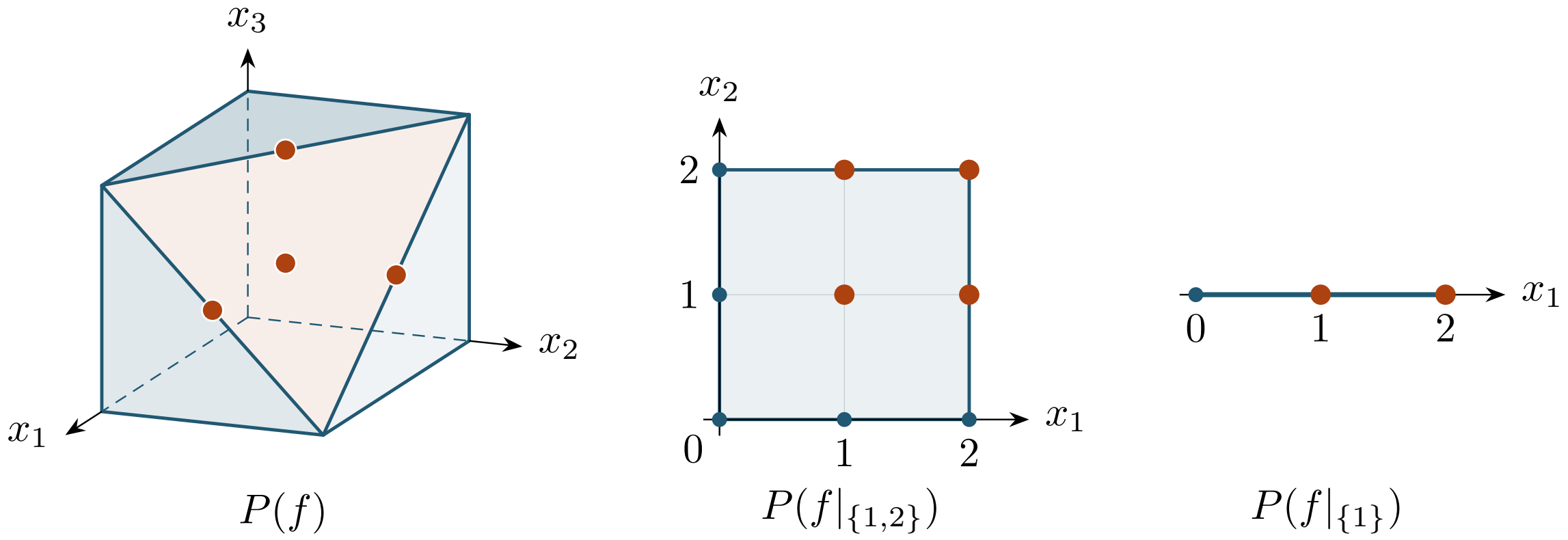

In the following example, we demonstrate how to obtain the Hessian matrices using the truncated cube in Example~\ref{ex:running-intro}, and highlight a key observation that will simplify the computations in the general case.

\begin{example}\label{ex:hessian}
Let $P(f)$ be the truncated cube in Example~\ref{ex:running-intro}. Since $H_f$ is a polynomial of degree $3$, the Hessian matrix of every first partial derivative of $H_f$ needs to have at most one positive eigenvalue for $H_f$ to be Lorentzian. By the symmetry of $P(f)$, it suffices to consider the derivatives in $z_3$ and $t$. In the first case, we have
\[
 \partial_{z_3}H_f=(2t+z_1)(2t+z_2).
\]
The quadratic vanishes on the hyperplane $2t+z_1=0$, so its Hessian
has at most one positive eigenvalue by Lemma~\ref{lem:signature}\eqref{itm:codim-1-eigenvalue}. This can also be seen directly by computing the Hessian matrix of $\partial_{z_3}H_f=4t^2+2tz_1+2tz_2+z_1z_2$. In fact, its Hessian matrix in the order $t,z_1,z_2,z_3$ is
\[
 \nabla^2\partial_{z_3}H_f=
 \begin{pmatrix}
  8&2&2&0\\
  2&0&1&0\\
  2&1&0&0\\
  0&0&0&0
 \end{pmatrix},
\]
which has eigenvalues $9,-1,0,0$. For the other
derivative, we have $\partial_{t}H_f=2z_1z_2+2z_1z_3 +2z_2z_3 +8t(z_1+z_2+z_3) +12t^2$ and hence the Hessian matrix is
\[
 \nabla^2\partial_t H_f=
 \begin{pmatrix}
  24&8&8&8\\8&0&2&2\\8&2&0&2\\8&2&2&0
 \end{pmatrix}.
\]
A direct calculation shows that $
14+2\sqrt{73},-2, -2, 14-2\sqrt{73}$ are the four eigenvalues of $\nabla^2\partial_t H_f$. Hence, $\nabla^2\partial_t H_f$ has one positive eigenvalue. Together with Lemma~\ref{lem:m-convex}, $H_f$ is Lorentzian.
\end{example}

We note that by Example~\ref{ex:running-intro}, the homogeneous polynomial associated with the restricted polymatroid $P(f|_{\{1,2\}})$ is given by
\begin{align*}
  H_{f|_{\{1,2\}}}(t,z_1,z_2) &= W(f|_\emptyset)z_1z_2 +W(f|_{\{1\}})tz_2 + W(f|_{\{2\}})tz_1 +W(f|_{\{1,2\}})t^2\\
  &=z_1z_2 + 2tz_2+2tz_1+4t^2 = (2t+z_1)(2t+z_2).
\end{align*}
One observes, by Example~\ref{ex:hessian}, that $\partial_{z_3}H_f = H_{f|_{\{1,2\}}}$, and similarly $\partial_{z_2}H_f = H_{f|_{\{1,3\}}}$ and $\partial_{z_1}H_f = H_{f|_{\{2,3\}}}.$ These equalities are not coincidences. In fact, it is not difficult to show that for every rank function $f:2^E \to \Z_{\ge 0}$ we have $$\partial_{z_i}H_f=H_{f|_{E\setminus\{i\}}}.$$ 
Thus, every nonzero
derivative of order $n-2$ is a pure $t$-derivative of the restriction $H_{f|_S}$ for some $S \subseteq E$.
We may therefore study the Hessian matrix of $\partial_t^{n-2}H_f$ for general $f$ and $n\ge2$.

\section{The Hessian matrices}\label{subsec:hessian}

The observation in Section~\ref{sec:M-convexity} reduces the problem of the Hessian matrices of the partial derivatives of $H_f$ with respect to several variables to studying the Hessian matrices of the derivative $\partial_t^{n-2}H_f$ with respect to $t$, where $f:2^E\to\Z_{\ge 0}$ is an arbitrary rank function with $n = |E| \ge 2$. Since
\begin{equation*}
  H_f(t, \mathbf{z}) := \sum_{S \subseteq E} W(f|_S)\, t^{|S|} \prod_{i \notin S} z_i,
\end{equation*}
the terms with $t^{|S|}$ such that $|S| < n-2$ vanish after taking the derivative $\partial_t^{n-2}H_f$. Write
\[
 W=W(f),\qquad W_i=W(f|_{E\setminus\{i\}}),\qquad
 W_{ij}=W(f|_{E\setminus\{i,j\}})\quad(i\ne j).
\]
Because only the terms with $t^{|S|}$ such that $|S| \in \{n,n-1,n-2\}$ survive the differentiation, 
\begin{equation}\label{eq:n-2-derivative}
 \frac{\partial_t^{n-2}H_f}{(n-2)!}
 =\binom n2 Wt^2+(n-1)t\sum_i W_i z_i
          +\sum_{\{i,j\}\subseteq E}W_{ij}z_i z_j .
\end{equation}
Identifying $E$ with $[n]$, the Hessian matrix of this
normalized derivative with respect to the variables
$(t,z_1,\ldots,z_n)$ is
\begin{equation}\label{eq:hessian-matrix}
\frac{1}{(n-2)!}\nabla^2\partial_t^{n-2}H_f
=
\begin{pmatrix}
 n(n-1)W & (n-1)W_1 & (n-1)W_2 & \cdots & (n-1)W_n \\
 (n-1)W_1 & 0 & W_{12} & \cdots & W_{1n} \\
 (n-1)W_2 & W_{12} & 0 & \cdots & W_{2n} \\
 \vdots & \vdots & \vdots & \ddots & \vdots \\
 (n-1)W_n & W_{1n} & W_{2n} & \cdots & 0
\end{pmatrix}.
\end{equation}
For $\mathbf x=(x_i)_{i\in E}\in\R^E$, define
\begin{equation}\label{eq:def-ell-q}
    \ell(\mathbf x):=\sum_{i\in E}W_i x_i,
 \qquad
 q(\mathbf x):=2\sum_{\{i,j\}\subseteq E}W_{ij}x_ix_j.
\end{equation}
Let $A$ denote the matrix \eqref{eq:hessian-matrix}. Then, the quadratic form associated with
\eqref{eq:hessian-matrix} is
\begin{equation}\label{eq:phi}
 \Phi(y,\mathbf x)
 := (y,\mathbf x)A(y,\mathbf x)^T= n(n-1)Wy^2+2(n-1)y\,\ell(\mathbf x)+q(\mathbf x).
\end{equation}
For $W>0$, completing the square gives
\begin{equation}\label{eq:schur}
 \Phi(y,\mathbf x)=
 n(n-1)W\left(y+\frac{\ell(\mathbf x)}{nW}\right)^2
 +q(\mathbf x)-\frac{n-1}{nW}\ell(\mathbf x)^2 .
\end{equation}

The following lemma provides a characterization of when the Hessian matrix $\nabla^2\partial_t^{n-2}H_f$ has at most one positive eigenvalue under the assumption $W>0$. The case $W=0$ requires a separate argument, which we postpone to the subsequent sections.

\begin{lemma}\label{lem:W-positive-at-most-one-positive-eigenvalue}
    Suppose that $W >0$. Then, the Hessian matrix $\nabla^2\partial_t^{n-2}H_f$ has at most one positive eigenvalue if and only if 
\begin{equation}\label{eq:target-inequality}
 q(\mathbf x)\leq \frac{n-1}{nW}\ell(\mathbf x)^2
 \qquad\text{for all }\mathbf x\in\R^E.
\end{equation}
\end{lemma}
\begin{proof}
Suppose that the inequality \eqref{eq:target-inequality} holds for all $\mathbf{x} \in \R^E$. Note that $y+\frac{\ell(\mathbf x)}{nW}$ defines a linear functional. Consequently, by~\eqref{eq:schur}, we have
\[\Phi(y,\mathbf x)\leq
 n(n-1)W\left(y+\frac{\ell(\mathbf x)}{nW}\right)^2\]
for all $(y,\mathbf{x}).$ By Lemma~\ref{lem:signature}\eqref{itm:linear-functional-eigenvalue}, the normalized Hessian matrix
\eqref{eq:hessian-matrix} has at most one positive eigenvalue. Hence, so does the Hessian matrix $\nabla^2\partial_t^{n-2}H_f$.

Conversely, suppose that $\nabla^2\partial_t^{n-2}H_f$ has at most one positive eigenvalue. Then, so does the normalized matrix \eqref{eq:hessian-matrix}. Let
$\mathbf r=(1,\mathbf 0)$ and
$\mathbf v=(0,\mathbf x)$. Then
\[
 \Phi(\mathbf r)=n(n-1)W>0,
 \qquad
 \Phi(\mathbf v,\mathbf r)=(n-1)\ell(\mathbf x), \qquad \text{and} \qquad \Phi(\mathbf v)=q(\mathbf x).\]
 By Lemma~\ref{lem:signature}\eqref{itm:eigenvalue-orthogonal-complement}, we have 
 \[q(\mathbf x) = \Phi(\mathbf v) \leq \frac{\Phi(\mathbf v,\mathbf r)^2}{\Phi(\mathbf r)} = \frac{n-1}{nW}\ell(\mathbf x)^2. \qedhere\]
\end{proof}


\section{Finite differences in dimension two}\label{sec:dimension-2}

Given a rank function $f:2^E\to \Z_{\ge 0}$, we refer to the value $f(A)$ as the \emph{capacity} of $A$ (with respect to $f$). Our approach to proving \eqref{eq:target-inequality} relies on understanding how the number of positive
lattice points changes under increments of the rank function. Even more specifically, our approach relies on understanding the changes in positive lattice points when $f$ increases to $g = f+ \mathbf{D}$ where $\mathbf{D} : 2^E \to \{0, 1\}$ is a nondecreasing function with $D(\emptyset) = 0$. The changes in lattice-point counts admit natural interpretations in
terms of \emph{first} and \emph{second finite differences}. To clarify these concepts and facilitate the understanding of their subsequent generalizations in the next section, we first illustrate them using 2-dimensional integral polymatroids.

\subsection{First finite differences}\label{sec:first-finite-difference}

For every integral polymatroid in dimension two, we can write its rank function $\rho:2^{\{1,2\}} \to \Z_{\ge 0}$ as $\rho=(\alpha,\beta,\gamma)$ for some nonnegative integers $\alpha, \beta,$ and $\gamma$ with $\max(\alpha,\beta)\le \gamma\le \alpha+\beta$ (by the monotonicity and submodularity of $\rho$). Thus $\{1\}$ has capacity $\alpha$, $\{2\}$ has capacity $\beta$, and $\{1,2\}$ has capacity $\gamma$. Every lattice point $(u,v)$ in $P(\rho)$ satisfies
\[
  u\le \alpha,\qquad v\le \beta,\qquad u+v\le \gamma.
\]
We want a linear form $\lambda_\rho$ that gives the change in the number of positive lattice points when the capacity of each subset increases by at most one. Consider the following two cases.

\smallskip
\noindent\emph{Increasing the capacity of $\{1,2\}$ by 1.}
The resulting polymatroid has rank function $\rho +(0,0,1) = (\alpha, \beta, \gamma +1)$. Thus, the newly created positive lattice points $(u,v)$ are precisely those satisfying
\[1 \le u \le \alpha,\qquad 1 \le v \le \beta, \qquad u+v = \gamma +1.\]
Since $v = \gamma +1 - u$, the condition $\max(\alpha,\beta)\le \gamma\le \alpha+\beta$ implies that $\gamma + 1 - \beta \le u \le \alpha$. Thus, there are $\alpha+\beta-\gamma = W(\rho + (0,0,1)) - W(\rho)$ new positive lattice points created from increasing $\rho$ by $(0,0,1)$. For $\gamma=\alpha+\beta$, this expression is zero. In that
case, increasing the capacity of $\{1,2\}$ by 1 would no
longer give a rank function.

\smallskip
\noindent\emph{Increasing capacities in a coordinate direction.} For $i\in\{1,2\}$, consider the increment that increases
the capacity of every set containing $i$ by one and
leaves all other capacities unchanged.
The corresponding coordinate directions are
\[
\mathbf L_1=(1,0,1)
\qquad\text{and}\qquad
\mathbf L_2=(0,1,1).
\]

For the increment $\rho + \mathbf L_1 = (\alpha+1, \beta, \gamma + 1)$, new positive lattice points split into two disjoint classes. First, the points that exceed the original bound on $u$ must have $u = \alpha +1$ and satisfy $1 \le v \le \gamma -\alpha$ where $\gamma - \alpha \le \beta$ by submodularity. This class contains $\gamma - \alpha$ points. Second, the points that respect both original bounds but exceed the original capacity of $\{1,2\}$ satisfy $1 \le u \le \alpha, 1 \le v \le \beta, u+v = \gamma +1.$ By the preceding computation, this class contains $\alpha+\beta - \gamma$ points. Therefore
$$W(\rho + \mathbf L_1) - W(\rho) = (\gamma - \alpha) + (\alpha + \beta - \gamma) = \beta.$$
Similarly, for $\mathbf L_2 :=(0,1,1),$
$$W(\rho + \mathbf L_2) - W(\rho) = (\gamma - \beta) + (\alpha + \beta - \gamma) = \alpha.$$
The three natural boundary counts are thus $\gamma - \alpha, \gamma - \beta, \alpha + \beta -\gamma,$ associated respectively with the constraints indexed by $\{1\}, \{2\}, \{1,2\}$. These numbers motivate us to define 
the linear form $\lambda_\rho : \R^3 \to \R$ given by
\begin{equation}\label{eq:planar-lambda}
 \lambda_\rho(\mathbf X):=(\gamma-\alpha)x+(\gamma-\beta)y+(\alpha+\beta-\gamma)z
\end{equation}
for $\mathbf X=(x,y,z) \in \R^3$. Throughout the paper, we interchangeably identify a linear form with its coefficient vector (with respect to the
standard basis). For instance, the coefficients vector of $\lambda_\rho$ is \[(\gamma - \alpha, \gamma - \beta, \alpha + \beta -\gamma)^T.\] One observes that $\lambda_\rho(\mathbf L_1)=\beta$,
$\lambda_\rho(\mathbf L_2)=\alpha$. We leave the case $\mathbf{D} =(1,1,1)$ as an exercise for the reader. More generally, for every increment $\mathbf{D} = (x,y,z) \in \{0,1\}^3$ that is nondecreasing such that $\rho + \mathbf{D}$ is again a rank function, we have the \emph{first finite difference}
\[W(\rho +\mathbf{D}) - W(\rho) = \lambda_\rho (\mathbf{D}).\]

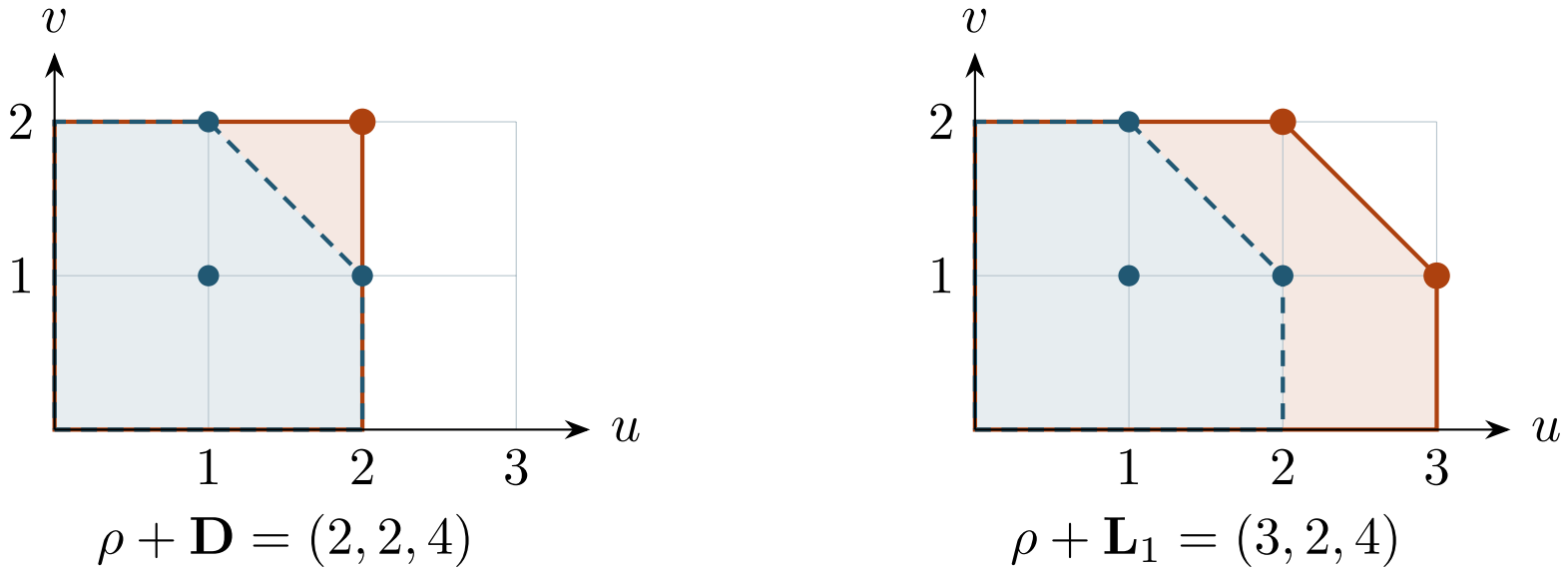
\begin{figure}[htbp]
\centering
\begin{tikzpicture}[x=1.02cm,y=1.02cm,>=Stealth,font=\small]
 \foreach \k in {0,1} {
  \begin{scope}[xshift=\k*6.1cm]
   \ifnum\k=0
    \def\shape{(0,0)--(2,0)--(2,2)--(0,2)--cycle}
    \node at (1.5,-.72) {$\rho+\mathbf D=(2,2,4)$};
   \else
    \def\shape{(0,0)--(3,0)--(3,1)--(2,2)--(0,2)--cycle}
    \node at (1.5,-.72) {$\rho+\mathbf L_1=(3,2,4)$};
   \fi
   \fill[point!12] \shape;
   \fill[edge!11] (0,0)--(2,0)--(2,1)--(1,2)--(0,2)--cycle;
   \draw[gridline!70,very thin,step=1.02cm] (0,0) grid (3,2);
   \draw[point,thick] \shape;
   \draw[edge,densely dashed,thick] (0,0)--(2,0)--(2,1)--(1,2)--(0,2)--cycle;
   \draw[->] (0,0)--(3.48,0) node[right] {$u$};
   \draw[->] (0,0)--(0,2.45) node[above] {$v$};
   \foreach \i in {1,2,3} \node[below] at (\i,0) {$\i$};
   \foreach \i in {1,2} \node[left] at (0,\i) {$\i$};
   \foreach \i/\j in {1/1,1/2,2/1} \fill[edge] (\i,\j) circle (2pt);
   \fill[point] (2,2) circle (2.5pt);
   \ifnum\k=1 \fill[point] (3,1) circle (2.5pt); \fi
  \end{scope}
 }
\end{tikzpicture}
\caption{Incrementing $\rho=(2,2,3)$ by $\mathbf{D} = (0,0,1)$ and $\mathbf L_1 = (1,0,1)$.}
\label{fig:increments}
\end{figure}

Figure~\ref{fig:increments} helps illustrate the two cases considered above. Starting from $\rho = (2,2,3)$, the increment $\mathbf D = (0,0,1)$ introduces the lattice point $(2,2)$, while the increment $\mathbf L_1$ introduces both $(2,2)$ and $(3,1)$. 

\subsection{Second finite differences}
We now want to understand the difference $\lambda_{\rho + \mathbf{D}} - \lambda_\rho$, which we refer to as the \emph{second difference}. The coefficient vector of $\lambda_\rho$ is
$(\gamma-\alpha,\gamma-\beta,\alpha+\beta-\gamma)^\top$. Increasing $\rho = (\alpha,\beta,\gamma)$ by $\mathbf{D} = (x,y,z)$ gives $\rho + \mathbf{D} = (\alpha + x, \beta + y, \gamma + z)$. Thus, $$\lambda_{\rho + \mathbf{D}} = (\gamma + z - \alpha - x, \gamma+z - \beta - y, \alpha + \beta + x + y - \gamma - z)^T.$$ Hence, the difference is given by
\begin{equation}\label{eq:matrix-Q}
    \lambda_{\rho +\mathbf{D}} - \lambda_\rho = \begin{pmatrix}z-x\\z-y\\x+y-z\end{pmatrix}
 =\underbrace{\begin{pmatrix}-1&0&1\\0&-1&1\\1&1&-1\end{pmatrix}}_{Q_\rho}
  \begin{pmatrix}x\\y\\z\end{pmatrix}.
\end{equation}
We use $Q_\rho$ for the $3\times 3$ matrix in \eqref{eq:matrix-Q}, $Q_\rho(\mathbf X,\mathbf Y)$ for
$\mathbf X^\top Q_\rho\mathbf Y$, and $Q_\rho[\mathbf X]$ for
$Q_\rho(\mathbf X,\mathbf X)$. Expanding and regrouping gives
\begin{equation}\label{eq:planar-Q}
 Q_\rho[\mathbf X]=-x^2-y^2-z^2+2xz+2yz=2xy-(z-x-y)^2.
\end{equation}
The restriction to coordinate directions has $z=x+y$, so it sees
only $2xy$. The extra square records precisely what this restriction
misses. For instance,  for the joint increment
$\mathbf D=(0,0,1)$, we have $Q_\rho[\mathbf D]=-1$.

\section{Finite differences in arbitrary dimensions}\label{sec:finite-differences}

Having seen the first and second differences in dimension two, we now extend these notions to arbitrary dimension. This generalization will extend
the linear form $\ell$ and the quadratic form $q$ defined in~\eqref{eq:def-ell-q}
to the $(2^n-1)$-dimensional space of
real-valued set functions on $E$, providing a path toward establishing~\eqref{eq:target-inequality}.


For a finite set $E$ let $V_E=\R^{2^E\setminus\{\emptyset\}}$.
A vector $\mathbf X=(X_A)_{\emptyset\ne A\subseteq E}$ in $V_E$ will be interchangeably viewed as a function $\mathbf{X}: 2^{E} \to \R$ given by $\mathbf{X}(A):= X_A$ (where we set $X(\emptyset) = 0$). For each nonempty subset $A \subseteq E$, let $b_f(A)$ denote the number of positive lattice points $\mathbf{u} \in \Z_{\ge 1}^A$ satisfying
\begin{equation}\label{eq:bf-def}
  \mathbf{u}(A) = f(A) + 1 \qquad \text{and} \qquad \mathbf{u}(B) \le f(B) \quad \text{for all } B \subsetneq A.
\end{equation}
In particular, $b_f(\{i\}) = 1$ for every $i \in E$ (taking $u_i = f(\{i\}) + 1 \ge 1$). For each $i\in E$, we define the \emph{coordinate direction} $\mathbf L_i\in V_E$ to be the vector with entries
\begin{align}\label{eq:coordinate-directions}
L_i(B)=\1_{\{i\in B\}} := \begin{cases}
    1 &\text{ if } i \in B\\
    0 &\text{otherwise}
\end{cases}.    
\end{align} 
We further define
$\lambda_f(\mathbf X)=\sum_A\lambda_{f,A}X_A$ and
$Q_f(\mathbf X,\mathbf Y)=\sum_{A,B}Q_{f,AB}X_A Y_B$, where $A$ and $B$ range over the nonempty subsets of $E$ and the coefficients are given by
\begin{equation}\label{eq:lam-Q-def}
\begin{aligned}
  \lambda_{f, A} &:= b_f(A)\, W(f/A) && (\emptyset \neq A \subseteq E), \\
  Q_{f, AB} = Q_{f, BA} &:= b_f(A)\, b_{f/A}(B \setminus A)\, W(f/B) && (\emptyset \neq A \subsetneq B \subseteq E), \\
  Q_{f, AB} &:= 0 && (A, B \text{ incomparable}),
\end{aligned}
\end{equation}
and define the diagonal entries $Q_{f, AA}$ by requiring that for every $i \in A$,
\begin{equation}\label{eq:row-sum}
  \sum_{B \ni i} Q_{f, AB} = 0.
\end{equation}
The consistency of \eqref{eq:row-sum}---that the resulting value of $Q_{f, AA}$ is
independent of the choice of $i \in A$---is proved as part of
Lemma~\ref{lem:unit-increment} below. Write
$Q_f[\mathbf X]=Q_f(\mathbf X,\mathbf X)$. Thus, $\lambda_f$ is a linear form and $Q_f$ is a symmetric bilinear form.

\begin{example}\label{ex:recover}
For the two dimensional polymatroid rank function $\rho=(\alpha,\beta,\gamma)$ considered in Section~\ref{sec:dimension-2}, the contraction by $\{1\}$ leaves one coordinate
of capacity $\gamma-\alpha$, and contraction by $\{2\}$ leaves capacity $\gamma-\beta$.
The joint excess count is $b_\rho(\{1,2\})=\alpha+\beta-\gamma$.
This gives \eqref{eq:planar-lambda}. Both strict inclusions of a
singleton in the pair have coefficient $1$ in $Q_\rho$, since both
excess counts are on singletons and the last block is empty.
The singletons are incomparable, so their mutual entry is zero.
The row conditions now give all three diagonal entries $-1$,
recovering \eqref{eq:planar-Q}.
\end{example}

The following lemma addresses our problem of determining the first and second finite differences. 

\begin{lemma}[Unit rank increment]\label{lem:unit-increment}
Let $f:2^E\to \Z_{\ge 0}$ be a rank function, and let $\mathbf{D} : 2^E \to \{0, 1\}$ be nondecreasing with $D(\emptyset) = 0$. Suppose that $f + \mathbf{D}$ is again the rank function of an integral polymatroid. The
row conditions \eqref{eq:row-sum} determine the diagonal
entries uniquely. Viewing $\mathbf D$ as a vector in $V_E$, we have
\begin{align}
     W(f + \mathbf{D}) - W(f) &= \lambda_f(\mathbf{D}), \label{eq:unit-inc}\\
     \lambda_{f+\mathbf{D}}(\mathbf{X}) - \lambda_f(\mathbf{X}) &= Q_f(\mathbf{D},
  \mathbf{X}) \quad \text{ for } \mathbf{X} \in V_E.\label{eq:second-difference}
\end{align}
\end{lemma}

\begin{proof}
\emph{First finite difference.}
Take a newly admitted lattice point $\mathbf{u} \in (P(f+\mathbf{D}) \setminus P(f))
\cap \Z_{\ge 1}^E$, and define the excess function $e(B) := \mathbf{u}(B) - f(B)$ for $B
\subseteq E$. Since $\mathbf{u}$ is modular (i.e., $\mathbf{u}(A) + \mathbf{u}(B) = \mathbf{u}(A\cup B) + \mathbf{u}(A\cap B)$) and $f$ is submodular, $e$ is supermodular.
Because $\mathbf{u} \in P(f+\mathbf{D}) \setminus P(f)$ and $D \le 1$, we have $\max_{B
\subseteq E} e(B) = 1$. By Lemma~\ref{lem:supermod-max}, there is a unique
inclusion-minimal maximizer $A \subseteq E$. Since $e(\emptyset) = 0$, we have $A \neq
\emptyset$. Moreover, because $\mathbf{u} \in P(f+\mathbf{D})$, it follows that $1 = e(A) = \mathbf{u}(A) - f(A) \le D(A)$. Thus $D(A) = 1$. By the minimality of $A$, the
restriction $\mathbf{u}|_A$ satisfies \eqref{eq:bf-def}. For every $C \subseteq E
\setminus A$,
\[
  \mathbf{u}(C) = \mathbf{u}(A \cup C) - \mathbf{u}(A) \le (f(A \cup C) + 1) - (f(A) + 1) = (f/A)(C),
\]
so $\mathbf{u}|_{E \setminus A} \in P(f/A) \cap \Z_{\ge 1}^{E \setminus A}$.

Conversely, given a nonempty $A \subseteq E$ with $D(A) = 1$, a vector $\mathbf{u}|_A$
satisfying \eqref{eq:bf-def}, and a vector $\mathbf{u}|_{E \setminus A} \in P(f/A) \cap
\Z_{\ge 1}^{E \setminus A}$, glue them to form $\mathbf{u} \in \Z_{\ge 1}^E$. Then $\mathbf{u} \not\in P(f)$. For any $B
\supseteq A$, the contraction constraints give $e(B) \le 1 = D(A) = D(B)$ (as $\mathbf{D}$ is
nondecreasing and $\le 1$). For any $B \not\supseteq A$, we have $B \cap A \subsetneq A$, so $e(B
\cap A) \le 0$ by \eqref{eq:bf-def}, and supermodularity yields
\[
  e(B) \le e(B \cup A) + e(B \cap A) - e(A) \le 1 + 0 - 1 = 0 \le D(B).
\]
Thus, for every $B \subseteq E$, we have $\mathbf{u}(B) - f(B) = e(B) \le \mathbf{D}(B)$, or equivalently $\mathbf{u}(B) \le f(B)+ \mathbf{D}(B).$
Hence $\mathbf{u} \in (P(f+\mathbf{D}) \setminus P(f)) \cap \Z_{\ge 1}^E$. Moreover, since $e(A)=1$ and $e(B)\le0$ whenever
$B\not\supseteq A$, every maximizer of $e$ contains
$A$. Hence $A$ is the unique minimal maximizer of the excess function $e$. Summing over these disjoint
classes gives
\[
 W(f+\mathbf D)-W(f)=\sum_A b_f(A)\,W(f/A)\,D(A)=\lambda_f(\mathbf D).
\]

\emph{Second finite difference when $D(A)=0$.}
The restrictions to $A$ agree, so $b_{f+\mathbf D}(A)=b_f(A)$.
In the contraction, the increment at $C$ is $D(A\cup C)$, which
vanishes at $C = \emptyset$. Applying the first identity to $f/A$ gives
\begin{align*}
 \lambda_{f+\mathbf D,A}-\lambda_{f,A}
 &=b_f(A)\bigl(W((f+\mathbf D)/A)-W(f/A)\bigr)\\
 &=b_f(A)\bigl(W(f/A+\mathbf D/A)-W(f/A)\bigr)\\
 &=\sum_{B\supsetneq A}Q_{f,AB}D(B)\\
 &=\sum_B Q_{f,AB}D(B).
\end{align*}
The last equality holds since $D$ vanishes on subsets of $A$ and
the entries for incomparable sets are zero.

\emph{Second finite difference when $D(A)=1$.}
Fix a nonempty $A \subseteq E$ with $D(A) = 1$. Since $\mathbf{D}$ is nondecreasing,
$D(A \cup C) = 1$ for all $C \subseteq E \setminus A$, so $(f+\mathbf{D})/A = f/A$ and
we only need to compute $b_{f+\mathbf{D}}(A) - b_f(A)$.

Let $\cT_A$ be the set of all $\mathbf{u} \in \Z_{\ge 1}^A$ satisfying
\[
  e(A) = 2, \qquad e(B) \le 1 \quad (B \subsetneq A),
\]
where $e(B) = \mathbf{u}(B) - f(B)$. Call a proper subset $B \subsetneq A$ with $e(B) =
1$ a \emph{minimal violating set} of $\mathbf{u}$ if it is inclusion-minimal with this
property (necessarily $B \neq \emptyset$). For each $\emptyset \neq B \subsetneq A$, set
\[
  p_B := b_f(B)\, b_{f/B}(A \setminus B).
\]
We claim that exactly $p_B$ vectors in $\cT_A$ have $B$ as a minimal violating set.
Indeed, if $\mathbf{u} \in \cT_A$ has $B$ as a minimal violating set, then
$\mathbf{u}|_B$ satisfies \eqref{eq:bf-def} for $f|_B$, while $\mathbf{u}|_{A \setminus
B}$ satisfies $\mathbf{u}(A \setminus B) = (f/B)(A \setminus B) + 1$ and $\mathbf{u}(C)
\le (f/B)(C)$ for all $C \subsetneq A \setminus B$, i.e., \eqref{eq:bf-def} for $f/B$.
Conversely, gluing any two such pieces yields $\mathbf{u} \in \Z_{\ge 1}^A$ with $e(A) =
2$, $e(B') \le 1$ for all $B \subseteq B' \subsetneq A$, and for any $C \subsetneq A$
not containing $B$,
\[
  e(C) \le e(C \cup B) + e(C \cap B) - e(B) \le 2 + 0 - 1 = 1,
\]
since $C \cap B \subsetneq B$ implies $e(C \cap B) \le 0$. Thus $\mathbf{u} \in \cT_A$
and $B$ is a minimal violating set of $\mathbf{u}$.

Next, suppose $B$ and $C$ are distinct minimal violating sets of $\mathbf{u} \in \cT_A$.
Then $B \cap C \subsetneq B$, so $e(B \cap C) \le 0$. Supermodularity gives
\[
  2 = e(B) + e(C) \le e(B \cup C) + e(B \cap C) \le 2 + 0 = 2,
\]
which forces $e(B \cup C) = 2$ (hence $B \cup C = A$) and $e(B \cap C) = 0$. Since
$\mathbf{u}$ is modular, $e(B) + e(C) = e(A) + e(B \cap C)$ implies $f(B) + f(C) = f(A)
+ f(B \cap C)$. Combining this with the submodularity of $f + \mathbf{D}$ yields
\[
  D(B) + D(C) \ge D(A) + D(B \cap C) \ge 1 + 0 = 1,
\]
so $D(B)$ and $D(C)$ cannot both vanish.

Now compare $\cT_A$ with the set of vectors counted by $b_{f+\mathbf{D}}(A)$. Every
vector counted by $b_{f+\mathbf{D}}(A)$ lies in $\cT_A$ (as $D(A) = 1$ and $D(B) \le
1$). Conversely, a vector $\mathbf{u} \in \cT_A$ fails the constraint for
$b_{f+\mathbf{D}}(A)$ if and only if some proper subset $B' \subsetneq A$ satisfies
$\mathbf{u}(B') > f(B') + D(B')$, which forces $e(B') = 1$ and $D(B') = 0$. Passing to a
minimal violating subset $B \subseteq B'$ preserves $D(B) = 0$ by monotonicity of
$\mathbf{D}$. By the preceding paragraph, such a $B$ is unique. Therefore,
\begin{equation}\label{eq:b-inc-exc}
  b_{f+\mathbf{D}}(A) = |\cT_A| - \sum_{\emptyset \neq B \subsetneq A} (1 - D(B))\, p_B.
\end{equation}

The excluded classes in this formula are disjoint, even though a
point in $\cT_A$ can have more than one minimal violating set.

We now use a coordinate increment to determine the diagonal.
For $i\in A$, the function $f+\mathbf L_i$ is a rank function since
$\mathbf L_i$ is modular. Adding one to $u_i$ gives a bijection
between the vectors counted by $b_f(A)$ and $b_{f+\mathbf L_i}(A)$.
Indeed, in the latter set,
\[
 u_i=f(A)+2-\mathbf u(A\setminus\{i\})
       \ge f(A)+2-f(A\setminus\{i\})\ge2,
\]
so subtracting one preserves positivity. Substituting
$\mathbf D=\mathbf L_i$ in \eqref{eq:b-inc-exc} and rearranging gives
\[
 \sum_{\substack{B\subsetneq A\\i\in B}}p_B
   =b_f(A)-|\cT_A|+\sum_{\emptyset\ne B\subsetneq A}p_B .
\]
The right side is independent of $i$.
Since $Q_{f, AB} = p_B W(f/A)$ for $\emptyset \neq B \subsetneq A$, while every $B
\supsetneq A$ automatically contains every $i \in A$, it follows that $\sum_{B \ni i,\,
B \neq A} Q_{f, AB}$ is independent of $i \in A$. Hence \eqref{eq:row-sum} defines
$Q_{f, AA}$ uniquely and consistently.

Finally, subtracting \eqref{eq:b-inc-exc} for $\mathbf{D} = \mathbf{L}_i$ from
\eqref{eq:b-inc-exc} for $\mathbf{D}$, and multiplying by $W(f/A)$, gives
\[
  \lambda_{f+\mathbf{D}, A} - \lambda_{f, A} = \sum_{\emptyset \neq B \subsetneq A}
  Q_{f, AB} \bigl(D(B) - L_i(B)\bigr) = \sum_B Q_{f, AB} D(B),
\]
where the last equality uses \eqref{eq:row-sum} (i.e., $\sum_B Q_{f, AB} L_i(B) = 0$)
and the fact that $D(B) = L_i(B) = 1$ for every $B \supseteq A$.
\end{proof}

\begin{remark}[A combinatorial interpretation of $\lambda_f$]
\label{rem:lambda_f-interpretation}
Let
\[
  \mathcal B_f:=
  \left\{
    \mathbf u\in\Z_{\ge1}^E:
    \max_{A\subseteq E}
    \bigl(\mathbf u(A)-f(A)\bigr)=1
  \right\}.
\]
For each $\mathbf u\in\mathcal B_f$, let
$A_{\mathbf u}$ denote the unique inclusion-minimal
maximizer of the excess function
$A\mapsto\mathbf u(A)-f(A)$,
whose existence follows from
Lemma~\ref{lem:supermod-max}.

The bijection in the proof of
Lemma~\ref{lem:unit-increment}, applied to the increment
$D(A)=\1_{\{A\ne\emptyset\}}$, shows that for every nonempty $A\subseteq E$,
\[
  \#\{\mathbf u\in\mathcal B_f:A_{\mathbf u}=A\}
  =b_f(A)W(f/A)=\lambda_{f,A}.
\]
Consequently, for every $\mathbf X\in V_E$,
\[
  \lambda_f(\mathbf X)
  =\sum_{\mathbf u\in\mathcal B_f}X_{A_{\mathbf u}}.
\]
\end{remark}

To make some of the computations in the proof of Lemma~\ref{lem:unit-increment} more concrete, we illustrate them below on the truncated cube from Example~\ref{ex:running-intro}.

\begin{example}
In Example~\ref{ex:running-intro}, contraction by one element leaves
the triangle in the right panel of Figure~\ref{fig:slices}, which has
one positive lattice point. No pair has excess one within its singleton
bounds. For $A=E$, the excess vectors have sum $5$ and entries at
most $2$, so they are the three permutations of $(2,2,1)$. Thus
\[
 \lambda_f(\mathbf X)
 =X_{\{1\}}+X_{\{2\}}+X_{\{3\}}+3X_E.
\]
This can also be obtained using Remark~\ref{rem:lambda_f-interpretation}. We compute $\lambda_f$ by determining the elements of $\mathcal B_f$ and their corresponding minimal maximizers. In this case, \[ \mathcal B_f=\{(3,1,1),(1,3,1),(1,1,3),(2,2,1),(2,1,2),(1,2,2)\}.\] For the first three vectors, the minimal maximizers are $\{1\},\{2\},\{3\}$, respectively, whereas for the remaining three vectors, the minimal maximizer is $E$. Consequently, we obtain $\lambda_f(\mathbf X)=X_{\{1\}}+X_{\{2\}}+X_{\{3\}}+3X_E$, as computed earlier. In particular $\lambda_f(\mathbf L_i)=1+3=4$, the positive count on
the square obtained by deleting $i$.

We can also compute $Q_f$ directly. For a singleton inside a pair,
the final contraction has capacity zero. For a pair inside $E$,
the first excess count vanishes. Thus the only nonzero off-diagonal
entries link $\{i\}$ to $E$. Each equals $2$, since in the contracted
triangle the two excess points are $(1,2)$ and $(2,1)$.
The row conditions give
\[
 Q_f[\mathbf X]
 =-2\sum_i X_{\{i\}}^2+4X_E\sum_i X_{\{i\}}-2X_E^2 .
\]
On setting $X_A=\sum_{i\in A}x_i$, this reduces to
$4(x_1x_2+x_1x_3+x_2x_3)$, as required by \eqref{eq:def-ell-q}.
\end{example}

\subsection{A key lemma}

As a consequence of Lemma~\ref{lem:unit-increment}, we have the following relations for the coordinate directions $\mathbf{L}_i.$

\begin{lemma}[Coordinate directions]\label{lem:coord-dir}
For $i, j \in E$, write $W_i := W(f|_{E \setminus \{i\}})$ and $W_{ij} := W(f|_{E
\setminus \{i, j\}})$ for $i \neq j$. Then
\begin{equation}\label{eq:coord-eval}
  \lambda_f(\mathbf{L}_i) = W_i, \qquad Q_f(\mathbf{L}_i, \mathbf{L}_j) = \begin{cases} W_{ij}, & i \neq j, \\ 0, & i = j. \end{cases}
\end{equation}
\end{lemma}

\begin{proof}
Partition the positive lattice points of $P(f+\mathbf L_i)$ by the value of
$x_i$. Subtracting $\mathbf e_i$ gives a bijection from those with
$x_i\ge2$ to the positive lattice points of $P(f)$. Deleting $i$ gives a
bijection from those with $x_i=1$ to the positive lattice points of the
restriction to $E\setminus\{i\}$. The first identity now follows
from Lemma~\ref{lem:unit-increment}. Applying it again gives
\begin{align*}
 Q_f(\mathbf L_i,\mathbf L_j)
 &=\lambda_{f+\mathbf L_i}(\mathbf L_j)-\lambda_f(\mathbf L_j)\\
 &=W((f+\mathbf L_i)|_{E\setminus\{j\}})-W(f|_{E\setminus\{j\}}).
\end{align*}
When $i=j$ the restriction removes the increment. Otherwise, the
first identity on $E\setminus\{j\}$ evaluates this difference as $W_{ij}$.
\end{proof}

Consequently, setting $\mathbf X=\sum_i x_i\mathbf L_i$ gives
$\lambda_f(\mathbf X)=\ell(\mathbf x)$ and $Q_f[\mathbf X]=q(\mathbf x)$. Thus, we can establish \eqref{eq:target-inequality} in terms of the linear form $\lambda_f$ and the bilinear form $Q_f$. In fact, the following key lemma establishes even stronger results that are essential for determining the number of positive eigenvalues of the Hessian matrix $\nabla^2\partial_t^{n-2}H_f$. We abbreviate $W(f),\lambda_f,Q_f$
to $W,\lambda,Q$ when $f$ is fixed.

\begin{lemma}\label{lem:quad-ineq}
Let $f : 2^E \to \Z_{\ge 0}$ be a rank function on $E$ with $n =
|E| \ge 1$. The following statements hold.
\begin{enumerate}
  \item\label{itm:W-positive} If $W > 0$, then $Q[\mathbf{X}] \le \dfrac{n-1}{nW}\,
  \lambda(\mathbf{X})^2$ for every $\mathbf{X} \in V_E$.
  \item\label{itm:W-zero-lambda-not-zero} If $W = 0$ and $\lambda \neq 0$, then $Q[\mathbf{X}] \le 0$ for every
  $\mathbf{X} \in \ker \lambda$.
  \item\label{itm:W-zero-lambda-zero} If $W = 0$ and $\lambda = 0$, then $Q$ has at most one positive eigenvalue.
\end{enumerate}
In particular, $Q$ has at most one positive eigenvalue in all three cases (by
Lemma~\ref{lem:signature}~\eqref{itm:codim-1-eigenvalue}--~\eqref{itm:linear-functional-eigenvalue}).
\end{lemma}

We develop the auxiliary results needed for the proof
of Lemma~\ref{lem:quad-ineq} in the following sections
and complete the proof in Section~\ref{sec:induction}.

\section{Slicing along a coordinate}\label{sec:slicing}

To establish Lemma~\ref{lem:quad-ineq}, we will proceed by induction. This requires us to understand the slices of the polymatroid $P(f)$ by coordinate hyperplanes. More precisely, for $p \in E$ and a nonnegative integer $j$, the \emph{slice} of $P(f)$ by the hyperplane $x_p = j$ is the set
\[
  \{(x_i)_{i \in E\setminus \{p\}} \in \R^{E\setminus \{p\}}: \mathbf{x} \in P(f),\ x_p=j\}.
\]
Equivalently, the slice is the projection of
$P(f)\cap\{\mathbf x:x_p=j\}$ onto the coordinates
indexed by $E\setminus\{p\}$. The following example illustrates this concept using the truncated cube in Example~\ref{ex:running-intro}.

\begin{example}\label{ex:running-slice}
Fix $x_3=j$ in Example~\ref{ex:running-intro}. The remaining coordinates
satisfy 
\[0\le x_1,x_2\le2 \text{ and } x_1+x_2\le4-j,\]
which again form an integral polymatroid in $\R^{\{1,2\}}_{\ge 0}$ for every $j \in \{0,1,2\}$. We write $f_j$ for the rank function of this resulting polymatroid. We list the values of the rank functions $f_j$ on the ground set $\{1,2\}$ in the order $\{1\},\{2\},\{1,2\}$, omitting
the empty set.
\begin{figure}[htbp]
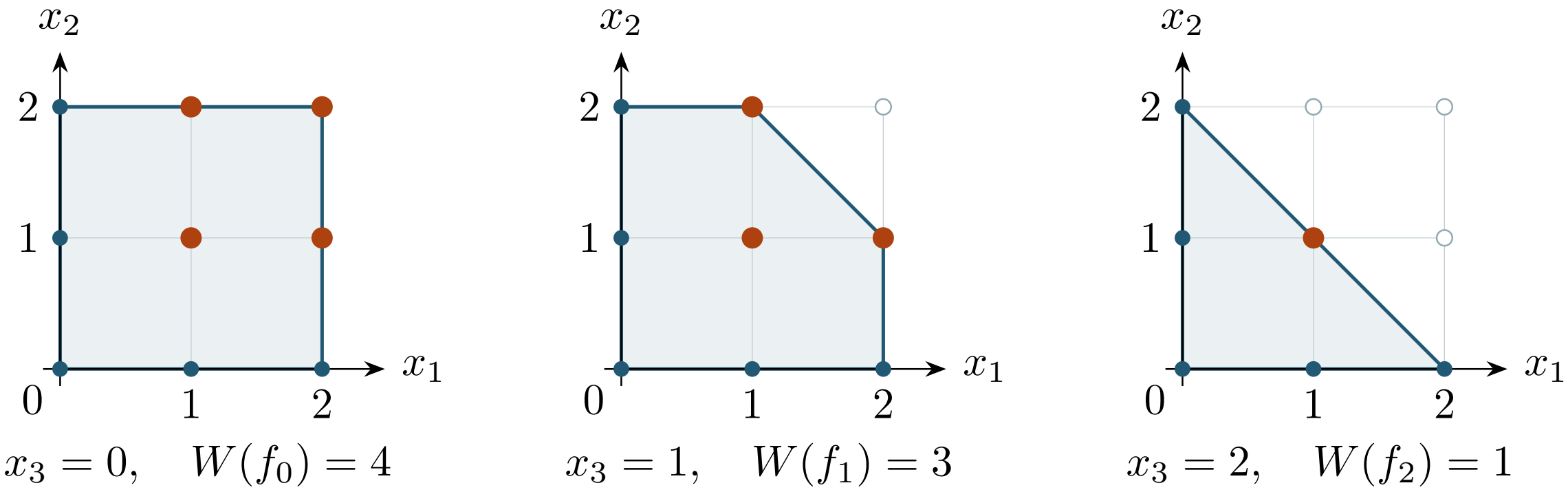

\centering
\resizebox{.93\linewidth}{!}{%
  \sliceplot{0}{x_3=0,\quad W(f_0)=4}
  \hspace{1.5em}%
  \sliceplot{1}{x_3=1,\quad W(f_1)=3}
  \hspace{1.5em}%
  \sliceplot{2}{x_3=2,\quad W(f_2)=1}%
}
\caption{The three slices of $P(f)$ at integer heights.}
\label{fig:slices}
\end{figure}
Thus
\[
 f_0=(2,2,4),\qquad f_1=(2,2,3),\qquad f_2=(2,2,2).
\]
Figure~\ref{fig:slices} shows
that these slices contain $9,8,6$ lattice points, respectively, of which
$4,3,1$ are positive lattice points. In particular,
$W(f)=W(f_1)+W(f_2)=3+1$. 

A coordinate increment in direction $\mathbf L_i$ increases the capacity of every set containing $i$ by one. In the plane, the two resulting directions are $\mathbf L_1=(1,0,1)$ and $\mathbf L_2=(0,1,1)$. But consecutive slices differ by
\begin{equation}\label{eq:joint}
 f_0-f_1=f_1-f_2=\mathbf D=(0,0,1).
\end{equation}
Every linear combination of $\mathbf L_1,\mathbf L_2$ has the form
$(x,y,x+y)$. The direction $\mathbf D$ changes only the joint bound,
so it lies outside their span. This observation motivates introducing the space $V_E$ in Section~\ref{sec:finite-differences} to accommodate all the directional changes $\mathbf{D}$.

\end{example}

As illustrated in Example~\ref{ex:running-slice}, slicing an integral polymatroid at an integral height can produce another integral polymatroid on a smaller ground set. The following lemma shows that this holds at every integral height within the admissible range.

\begin{lemma}[Coordinate slices]\label{lem:coordinate-slice}
Let $f : 2^E \to \Z_{\ge 0}$ be a rank function. Fix $p \in E$, and put $F = E \setminus \{p\}$ and
$h = f(\{p\})$. For each integer $0 \le j \le h$, define
$f_j : 2^F \to \Z_{\ge 0}$ by
\begin{equation}\label{eq:f_j}
    f_j(A) := \min\{f(A), f(A \cup \{p\}) - j\}
  \qquad \text{ for } A \subseteq F.
\end{equation}
Then $f_j$ is a rank function on $F$.
Moreover, $P(f_j)$ is an integral polymatroid that is the projection of the section of $P(f)$ at
$x_p=j$ onto the coordinates in $F$, i.e.,
\[
  P(f_j)
  = \{(x_i)_{i \in F} \in \R^F: \mathbf{x} \in P(f),\ x_p=j\}.
\]
\end{lemma}

\begin{proof}
The values of $f_j$ are nonnegative because
$f(A \cup \{p\}) \ge f(\{p\}) = h \ge j$.
They are integers by definition. Normalization follows from $ f_j(\emptyset)
  = \min\{f(\emptyset), f(\{p\})-j\}
  = \min\{0,h-j\}=0$. Both $A \mapsto f(A)$ and $A \mapsto f(A \cup \{p\})-j$ are nondecreasing, and hence so is their minimum $f_j$. 
  
To prove submodularity, define $k : 2^E \to \Z$ by $ k(S) := f(S)-j\1_{\{p \in S\}}$. Since $S \mapsto \1_{\{p \in S\}}$ is modular, $k$ is submodular.
For every $A \subseteq F$, writing $Ap=A\cup\{p\}$, we have
$f_j(A)=\min\{k(A),k(Ap)\}$.
Given $A,B \subseteq F$, choose $S \in \{A,Ap\}$ and
$T \in \{B,Bp\}$ attaining the two minima in $f_j(A)$ and $f_j(B)$.
Then $S \cup T$ is either $A \cup B$ or $(A \cup B)p$, while
$S \cap T$ is either $A \cap B$ or $(A \cap B)p$. Consequently,
\begin{align*}
  f_j(A)+f_j(B)
  &= k(S)+k(T)\ge k(S\cup T)+k(S\cap T)\ge f_j(A\cup B)+f_j(A\cap B).
\end{align*}
Thus $f_j$ is an integral polymatroid rank function.

Finally, in the section $x_p=j$, the constraints indexed by $A$ and
$Ap$ become $\mathbf{x}(A)\le f(A)$ and $\mathbf{x}(A)\le f(Ap)-j$. Together they are equivalent to $\mathbf{x}(A)\le f_j(A)$.
This proves the stated projection formula.
\end{proof}


As in Lemma~\ref{lem:coordinate-slice}, fix $p\in E$ with $|E|\ge2$, and write $F=E\setminus\{p\}$,
$Ap=A\cup\{p\}$ for $A\subseteq F$, and $h=f(\{p\})$.
For each integer $0\le j\le h$, let
\begin{equation}\label{eq:rank-slice}
 f_j(A)=\min\{f(A),f(Ap)-j\},\qquad u_A=f(Ap)-f(A)
 \quad(0\le j\le h).
\end{equation}
The two bounds in \eqref{eq:rank-slice} agree at the threshold $u_A$.

Submodularity and monotonicity of $f$ gives $h=u_\emptyset\ge u_A\ge u_B\ge0$ for
$A\subseteq B\subseteq F$. For $1\le j\le h$, moving down one level therefore gives a
nondecreasing unit increment
\begin{equation}\label{eq:D}
 f_{j-1}=f_j+\mathbf D_j\qquad \text{where} \qquad D_j(A)=\1_{\{u_A<j\}} :=
       \begin{cases}
           1&\text{ if } u_A < j\\
           0&\text{ if } u_A \ge j
       \end{cases}.
\end{equation}
Since $D_j(\emptyset)=0$, Lemma~\ref{lem:unit-increment} applies.
Set 
\begin{equation}\label{eq:def-w_j-lambda_j-Q_j}
    w_j=W(f_j),\qquad \lambda_j=\lambda_{f_j}, \qquad \text{and} \qquad Q_j=Q_{f_j}.
\end{equation}
By Lemma~\ref{lem:unit-increment}, for $1\le j\le h$,
\begin{equation}\label{eq:adjacent}
 v_j:=w_{j-1}-w_j=\lambda_j(\mathbf D_j)\ge0 \qquad \text{ and } \qquad
 Q_j(\mathbf D_j,\mathbf X)=\lambda_{j-1}(\mathbf X)-\lambda_j(\mathbf X).
\end{equation}
These two identities will allow us to move terms between consecutive
slices.


We now aim to understand how $W:= W(f)$, $\lambda := \lambda_f$, and $Q:= Q_f$ are related to $w_j, \lambda_j,$ and $Q_j$ defined in~\eqref{eq:def-w_j-lambda_j-Q_j}. Given a vector $\mathbf X = (X_A)_{\emptyset\ne A \subseteq E}\in V_E$, we define $a:=X_{\{p\}}$ and the two vectors $\mathbf Y = (Y_A)_{\emptyset\ne A \subseteq F}$ and $\mathbf{Z} = (Z_A)_{\emptyset\ne A \subseteq F}$ in $V_F$ by setting $$Y_A:=X_A \qquad \text{and} \qquad Z_A:=X_{Ap}.$$ 
We further define the vector $\mathbf{X}_j = ((X_j)_A)_{\emptyset\ne A \subseteq F} \in V_F$ by
\begin{equation}\label{eq:test-slice}
 (X_j)_A=
 \begin{cases}
 Y_A,& j\le u_A,\\
 Z_A,& j>u_A.
 \end{cases}
\end{equation}
That is, in slice $j$, we choose the entry of $\mathbf{X}_j$ corresponding to the active bound
in \eqref{eq:rank-slice}, breaking ties in favor of $Y_A$. Set
\begin{equation}\label{eq:def-Delta_A-g_j}
    \Delta_A=Z_A-Y_A\qquad \text{and} \qquad g_j=\lambda_j(\mathbf X_j).
\end{equation}
We use $\mathbf X_0=\mathbf Y$ and the convention
$\mathbf X_{h+1}=\mathbf Z$ (there is no slice at height $h+1$).
At the transition from $j$ to $j+1$, exactly the entries with $u_A=j$
switch. For $0\le j\le h$, let
\begin{equation}\label{eq:R}
R_j(s):=\sum_{\substack{\emptyset\ne A\subseteq F\\u_A=j}}
         \lambda_{j,A}(\Delta_A+s)^2\ge0.
\end{equation}
Only $R_j(0)$ is needed at first. The parameter $s$ will enter when
we shift the slice vectors.

\begin{example}
\label{ex:test-slice}
We return to the truncated cube in
Example~\ref{ex:running-intro} and consider its three
slices in Figure~\ref{fig:slices}.
Recall that $E=\{1,2,3\}$, $p=3$, $F=\{1,2\}$,
and $h=2$.
At height $x_3=j$, the constraints on the remaining
coordinates are
\begin{align*}
  x_1\le \min\{2,4-j\},\qquad
  x_2\le \min\{2,4-j\},\qquad
  x_1+x_2\le \min\{4,4-j\}.
\end{align*}
Consequently, the thresholds are
\[
  u_{\{1\}}=u_{\{2\}}=2,
  \qquad u_{\{1,2\}}=0.
\]

Let $\mathbf X\in V_E$ be an arbitrary vector.
In the order $\{1\},\{2\},\{1,2\}$, we have
\[
  \mathbf Y=(X_{\{1\}},X_{\{2\}},X_{\{1,2\}}),
  \qquad
  \mathbf Z=(X_{\{1,3\}},X_{\{2,3\}},X_E).
\]
By \eqref{eq:planar-lambda}, we have $\lambda_0=(2,2,0)^\top,
  \lambda_1=(1,1,1)^\top,$ and $
  \lambda_2=(0,0,2)^\top.$ Applying \eqref{eq:test-slice} gives
\[
\begin{array}{c|c|c|c|c|c}
j & f_j & w_j & \mathbf X_j
& \text{Coefficients of }\lambda_j
& \lambda_j(\mathbf D)
\\ \hline
0 & (2,2,4) & 4
& (Y_{\{1\}},Y_{\{2\}},Y_F)
& (2,2,0)^\top & 0
\\
1 & (2,2,3) & 3
& (Y_{\{1\}},Y_{\{2\}},Z_F)
& (1,1,1)^\top & 1
\\
2 & (2,2,2) & 1
& (Y_{\{1\}},Y_{\{2\}},Z_F)
& (0,0,2)^\top & 2
\end{array}
\]
Indeed, the two bounds on $x_1+x_2$ coincide at $j=0$,
and the bound $4-j$ becomes strictly smaller for $j\ge1$.
Thus, the component indexed by $F$ switches from $Y_F$
to $Z_F$ at the transition from $j=0$ to $j=1$.
The singleton components remain unchanged throughout
the three slices. Hence
\begin{align*}
  g_0=2Y_{\{1\}}+2Y_{\{2\}},\qquad g_1=Y_{\{1\}}+Y_{\{2\}}+Z_F,\qquad g_2=2Z_F.
\end{align*}
Moreover, the switching components have zero coefficients
in the corresponding linear forms.
More precisely, by \eqref{eq:R},
\begin{align*}
  R_0(s)=\lambda_{0,F}(\Delta_F+s)^2=0,\qquad
  R_1(s)=0,\qquad
  R_2(s)=\sum_{i=1}^2\lambda_{2,\{i\}}(\Delta_{\{i\}}+s)^2=0.
\end{align*}
Thus, all the correction terms vanish in this example (which is not the case for general integral polymatroids). In particular, taking
$\mathbf X=\mathbf L_1+\mathbf L_2+\mathbf L_3$,
so that $X_A=|A|$, gives
\[
  \mathbf X_0=(1,1,2),\qquad
  \mathbf X_1=\mathbf X_2=(1,1,3),
\]
and hence
\[
  g_0=4,\qquad g_1=5,\qquad g_2=6.
\]
We will return to this choice of $\mathbf X$ in
Example~\ref{ex:one free-parameter-in-the-truncated-cube}.
\end{example}

The next lemma shows how $W$, $\lambda$, and $Q$ are related to $w_j, \lambda_j,$ and $Q_j$.

\begin{lemma}[Slicing identities]\label{lem:slicing}
For every $\mathbf X\in V_E$,
\begin{align}
 W&=\sum_{j=1}^h w_j,\qquad
 \lambda(\mathbf X)=\sum_{j=1}^h g_j+a w_h,\label{eq:slice-W-lam}\\
 Q[\mathbf X]&=\sum_{j=1}^h Q_j[\mathbf X_j]
 -\sum_{j=0}^h R_j(0)+2a\lambda_h(\mathbf Z)
 -a^2\sum_{\emptyset\ne A\subseteq F}\lambda_{h,A}.\label{eq:slice-Q}
\end{align}
\end{lemma}

\begin{proof}
A positive lattice point has $1\le x_p\le h$. Sorting such points by $x_p$
proves the identity for $W$.

\smallskip
\noindent\emph{The linear terms.}
By Remark~\ref{rem:lambda_f-interpretation},
the coefficient $\lambda_A$ counts the vectors
$\mathbf x\in\mathcal B_f$ whose unique minimal maximizer is $A$.
We partition these vectors according to the value
of their $p$-th coordinate.
For every nonempty $A\subseteq F$, we claim that
\begin{equation}\label{eq:lam-slice-comp}
 \lambda_A=\sum_{j=1}^{u_A}\lambda_{j,A},\qquad
 \lambda_{Ap}=\sum_{j=u_A+1}^h\lambda_{j,A},\qquad
 \lambda_{\{p\}}=w_h .
\end{equation}
Indeed, $f_h=f/\{p\}$, proving the last identity. In
$\lambda_A=b_f(A)W(f/A)$, the element $p$ belongs to the contraction,
so $1\le x_p=j\le u_A$. At these heights $f_j|_A=f|_A$, and the
slice of $f/A$ has rank
\[
 \min\{f(A\cup C),f((A\cup C)p)-j\}-f(A)=(f_j/A)(C)
 \quad(C\subseteq F\setminus A).
\]
This proves the first identity. In $\lambda_{Ap}$, the excess
condition on $Ap$ and the upper bound on $A$ require
$x_p=j\ge u_A+1$. Fixing such a $j\le h$ gives
$\mathbf x(A)=f_j(A)+1$. For each $B\subsetneq A$ the two
constraints on $B$ and $Bp$ combine into $\mathbf x(B)\le f_j(B)$.
Conversely these conditions imply all proper-subset constraints on
$Ap$, including $\mathbf x(A)\le f(A)$ since $j>u_A$.
The remaining contraction is $f_j/A=f/(Ap)$ because
$u_{A\cup C}\le u_A<j$. This proves the second identity.
Multiplying by the corresponding entries of $\mathbf X$ gives
\eqref{eq:slice-W-lam}.

\smallskip
\noindent\emph{The off-diagonal terms.}
For $\emptyset\ne A\subsetneq B\subseteq F$, the three blocks in
\eqref{eq:lam-Q-def} give three possible positions for $p$. Slicing
the block containing $p$ gives
\begin{equation}\label{eq:Q-slice-offdiag}
\begin{aligned}
 Q_{A,B}   &=\sum_{1\le j\le u_B}(Q_j)_{A,B}
    &&\text{($p$ in the last block)},\\
 Q_{A,Bp}  &=\sum_{u_B<j\le u_A}(Q_j)_{A,B}
    &&\text{($p$ in the middle block)},\\
 Q_{Ap,Bp} &=\sum_{u_A<j\le h}(Q_j)_{A,B}
    &&\text{($p$ in the first block)}.
\end{aligned}
\end{equation}
In the first line $f_j|_B=f|_B$ and we slice $f/B$. In the last
line the excess count on $Ap$ is sliced as above and
$f_j/A=f/(Ap)$. For the middle line, apply the same reasoning to
the excess count on $(B\setminus A)\cup\{p\}$ in $f/A$.
The singleton capacity of $p$ is $u_A$, and its marginal rank
over $B\setminus A$ is $u_B$. This gives $u_B<j\le u_A$, with
$f_j|_A=f|_A$ and $f_j/B=f/(Bp)$. These are precisely the three
ranges in which the two entries of $\mathbf X_j$ are
$(Y_A,Y_B)$, $(Y_A,Z_B)$ and $(Z_A,Z_B)$, respectively.
The pair $(Z_A,Y_B)$ cannot occur since $u_B\le u_A$.

Two types of off-diagonal entries remain. They are
\[
 Q_{A,Ap}=b_f(A)W(f/(Ap))=\lambda_{u_A,A},
 \qquad Q_{\{p\},Ap}=\lambda_{h,A}.
\]
The first equality uses both $f_{u_A}|_A=f|_A$ and
$f_{u_A}/A=f/(Ap)$. The second uses $f_h=f/\{p\}$.
No individual slice contains both $Y_A$ and $Z_A$.
The missing cross term comes from
\[
 -\lambda_{u_A,A}(Z_A-Y_A)^2
 =2\lambda_{u_A,A}Y_A Z_A-\lambda_{u_A,A}(Y_A^2+Z_A^2).
\]
This is the reason for the negative squares in \eqref{eq:slice-Q}.
The terms involving $aZ_A$ come from $2a\lambda_h(\mathbf Z)$.

\smallskip
\noindent\emph{The diagonal terms.}
For the row $A$ or $Ap$ choose $i\in A$. Restricting $\mathbf L_i$
to any slice by \eqref{eq:test-slice} gives the corresponding
coordinate direction on $F$. Thus each slice form satisfies the
required row sum for that row. The two entries $Y_A,Z_A$ of this
direction agree, so the difference squares have zero row sum as
well. The term involving $aZ_A$ adds nothing to this row sum since
$i\ne p$. Finally \eqref{eq:row-sum} in row $\{p\}$ forces the
diagonal entry $-\sum_A\lambda_{h,A}$. All entries agree.
\end{proof}

\section{Choosing the shifts}\label{sec:shift}
Write $n=d+1$ and suppose for the moment that $h\ge1$ and all
$w_j$ are positive. Lemma~\ref{lem:quad-ineq}\eqref{itm:W-positive} in dimension
$d$ gives
\[
 Q_j[\mathbf X_j]\le\frac{d-1}{d}\frac{g_j^2}{w_j}.
\]
There are two difficulties. First, the linear form in \eqref{eq:slice-W-lam}
contains the extra term $a w_h$. Second, even if $a=0$, the Cauchy--Schwarz inequality gives
\[
 \sum_{j=1}^h\frac{g_j^2}{w_j}
 \ \ge\ \frac{(\sum_{j=1}^h g_j)^2}{\sum_{j=1}^h w_j},
\]
whereas we need an upper bound. To overcome these difficulties, we will redistribute the linear
terms while keeping their sum fixed. The aim is to attain equality in this last comparison for the redistributed terms.


\begin{example}\label{ex:one free-parameter-in-the-truncated-cube}
    We continue Example~\ref{ex:test-slice} with
$\mathbf X=\mathbf L_1+\mathbf L_2+\mathbf L_3$,
so that $X_A=|A|$.
By Lemma~\ref{lem:coord-dir},
\[
  W=4,\qquad
  \lambda(\mathbf X)=3\cdot4=12,\qquad
  Q[\mathbf X]=2\cdot3\cdot2=12.
\]
Recall that $a=1$,
$\mathbf X_1=\mathbf X_2=(1,1,3)$,
and all the correction terms $R_j$ vanish identically.
Moreover, by \eqref{eq:joint},
\[
  \mathbf D_1=\mathbf D_2=\mathbf D=(0,0,1).
\]
Combining Example~\ref{ex:test-slice} with
\eqref{eq:planar-Q}, we obtain
\[
\begin{array}{c|ccccc}
 j&w_j&v_j=w_{j-1}-w_j&g_j&Q_j[\mathbf X_j]& g_j/w_j\\ \hline
 1&3&1&1+1+3=5&2-(3-1-1)^2=1&5/3\\
 2&1&2&2\cdot3=6&2-(3-1-1)^2=1&6
\end{array}
\]
For instance, \eqref{eq:slice-W-lam} gives $5+6+1=12$, and
\eqref{eq:slice-Q} gives $1+1+2\cdot6-2=12$.

\smallskip
\noindent\emph{Keeping the quadratic form fixed.}
Shift the second vector to $\mathbf U_2=\mathbf X_2+s\mathbf D$,
leaving $\mathbf U_1=\mathbf X_1$. This is allowed for every real $s$
because the ranks stay fixed. Put $G_j=\lambda_j(\mathbf U_j)$.
The four quantities we need are
\[
 G_1=5,\quad G_2=6+2s,\qquad
 Q_1[\mathbf U_1]=1,\quad Q_2[\mathbf U_2]=2-(1+s)^2.
\]
To see how to compensate for this shift, start from the top slice
in \eqref{eq:slice-Q}. Its contribution at $s=0$ is
$Q_2[\mathbf X_2]+2g_2-v_2$. Why should the coefficient of $2G_2$
change from $1$ to $1+s$? By \eqref{eq:adjacent}, the shift adds
$2s(\lambda_1(\mathbf X_2)-g_2)$ to the part of $Q_2[\mathbf U_2]$
linear in $s$. To recover $2g_2$ after the subtraction of $2sg_2$,
we need $2(1+s)G_2$, since $G_2=g_2+sv_2$.
Using the same coefficient in the square term gives the change
\[
 \underbrace{2-(1+s)^2+2(1+s)(6+2s)-2(1+s)^2}_{11+10s+s^2}
 -11=10s+s^2=2sG_1+s^2v_1 .
\]
The first slice absorbs exactly this change with coefficient $-s$.
Thus the same expression works on both slices. Define
\[
 \beta_1:=-s,\quad\beta_2:=1+s,\qquad
 T_j:=Q_j[\mathbf U_j]+2\beta_jG_j-\beta_j^2v_j .
\]
We obtain
\begin{equation}\label{eq:cancel-example}
 T_1=1-10s-s^2,\qquad T_2=11+10s+s^2,\qquad T_1+T_2=12.
\end{equation}
The two contributions depend on $s$, but their sum is fixed.
An individual contribution can be negative, as the following values show.
\[
\begin{array}{r|rr|r}
 s&T_1&T_2&T_1+T_2\\ \hline
 0&1&11&12\\
 -1&10&2&12\\
 -2&17&-5&12\\
 -4/3&113/9&-5/9&12
\end{array}
\]

\smallskip
\noindent\emph{Finding the quantity to equalize.}
Apply the two-dimensional bound to the shifted vector. Completing
a square gives, for $w>0$,
\[
 \frac{G^2}{2w}+2\beta G
 =\frac{2}{3w}(G+\beta w)^2-\frac{1}{6w}(G-2\beta w)^2 .
\]
Since $v_j\ge0$, it follows that $T_j\le 2M_j^2/(3w_j)$ with
\[
 M_j=G_j+\beta_j w_j,\qquad
 M_1=5-3s,\qquad M_2=7+3s.
\]
We have $M_1+M_2=12=\lambda(\mathbf X)$ for every $s$. The resulting
upper bound is
\begin{align}
 Q[\mathbf X]&\le\frac23\left(\frac{(5-3s)^2}{3}+(7+3s)^2\right)
       =24+8\left(s+\frac43\right)^2.\label{eq:example-bound}
\end{align}
It is smallest at $s=-4/3$, where $(M_1,M_2)=(9,3)$ and
\[
 \frac{M_1}{w_1}=\frac{M_2}{w_2}=3=\frac{\lambda(\mathbf X)}{W}.
\]
At this value $\mathbf U_2=(1,1,5/3)$, and the ratios $G_1/w_1=5/3$
and $G_2/w_2=10/3$ are still different. The square completion explains
why we equalize $M_j/w_j$. The resulting estimate is $12\le24$, with $24=\frac23\lambda(\mathbf X)^2/W$.
Equality in the comparison of the ratios need not give equality in
the final inequality, since the square completion discarded nonnegative
terms.
\end{example}

\section{A recursion}\label{sec:recursion}

Assume $h\ge1$. Introduce real numbers $s_1,\ldots,s_{h+1}$ with
\begin{equation}\label{eq:endpoints}
 s_1=0,\qquad s_{h+1}=-a.
\end{equation}
In Example~\ref{ex:one free-parameter-in-the-truncated-cube}, we used $(s_1,s_2,s_3)=(0,s,-1)$. For $1\le j\le h$
set
\begin{equation}\label{eq:shift-vars}
\begin{aligned}
 \mathbf U_j&=\mathbf X_j+s_j\mathbf D_j,
 &G_j&=\lambda_j(\mathbf U_j)=g_j+s_jv_j,\\
 \beta_j&=s_j-s_{j+1},
 &M_j&=G_j+\beta_jw_j,\\
 T_j&=Q_j[\mathbf U_j]+2\beta_jG_j-\beta_j^2v_j. &&
\end{aligned}
\end{equation}
We first determine the shifts from the linear terms. The identity
$v_j=w_{j-1}-w_j$ gives
\begin{equation}\label{eq:M}
 M_j=g_j+s_jw_{j-1}-s_{j+1}w_j,\qquad
 \sum_{j=1}^h M_j=\sum_{j=1}^h g_j+a w_h=\lambda(\mathbf X).
\end{equation}
Thus, for $1\le j<h$, $s_{j+1}w_j$ is subtracted from slice $j$ and added to slice $j+1$. This also explains the endpoint conditions in \eqref{eq:endpoints}.

When $w_1,\ldots,w_h>0$, put $\theta=\lambda(\mathbf X)/W$.
Expanding the squares and using \eqref{eq:M} gives the weighted
variance identity
\begin{equation}\label{eq:variance}
 \sum_{j=1}^h\frac{M_j^2}{w_j}
 =\frac{\lambda(\mathbf X)^2}{W}
    +\sum_{j=1}^h w_j\left(\frac{M_j}{w_j}-\theta\right)^2 .
\end{equation}
The entire excess vanishes if $M_j=\theta w_j$ for each $j$.
Solving \eqref{eq:M} for the next shift gives
\begin{equation}\label{eq:recurrence}
 s_{j+1}=\frac{g_j+s_jw_{j-1}-\theta w_j}{w_j}
        =\frac{\sum_{i=1}^j(g_i-\theta w_i)}{w_j}.
\end{equation}
Starting with $s_1=0$ determines all subsequent shifts. There is no
additional equation to solve at the top. Indeed,
\[
 s_{h+1}w_h=\sum_{i=1}^h g_i-\theta W
           =\lambda(\mathbf X)-a w_h-\lambda(\mathbf X)=-a w_h.
\]
This proves the required terminal condition. It remains to show that
this freedom in the linear terms is compatible with the quadratic form.

\begin{lemma}[Shift identity]\label{lem:shift}
For $h\ge1$ and any shifts satisfying \eqref{eq:endpoints},
\begin{equation}\label{eq:shift}
 Q[\mathbf X]=\sum_{j=1}^h T_j-\sum_{j=0}^h R_j(s_{j+1})
 \ \le\ \sum_{j=1}^h T_j .
\end{equation}
This identity also holds when some $w_j$ vanish.
\end{lemma}

\begin{proof}
Fix a slice and abbreviate $s=s_j$, $t=s_{j+1}$.
By lilinearity and \eqref{eq:adjacent},
\begin{align*}
 Q_j[\mathbf U_j]
 &=Q_j[\mathbf X_j]+2s\,Q_j(\mathbf D_j,\mathbf X_j) +s^2 Q_j[\mathbf D_j]\\
 &=Q_j[\mathbf X_j]+2s\bigl(\lambda_{j-1}(\mathbf X_j)-g_j\bigr) +s^2\bigl(\lambda_{j-1}(\mathbf D_j)-v_j\bigr).
\end{align*}
The two correction terms in $T_j$ give
\[
 2(s-t)(g_j+sv_j)-(s-t)^2v_j=2(s-t)g_j+(s^2-t^2)v_j .
\]
In particular, the product $st$ disappears. Adding the two expansions
cancels $-2sg_j$ and $-s^2v_j$ and leaves
\begin{equation}\label{eq:T-expand}
 T_j=Q_j[\mathbf X_j]+2s\lambda_{j-1}(\mathbf X_j)
   +s^2\lambda_{j-1}(\mathbf D_j)-2t g_j-t^2v_j.
\end{equation}

For $1\le j<h$, the terms involving $t=s_{j+1}$ in $T_j+T_{j+1}$ are
\begin{align*}
 2t\lambda_j(\mathbf X_{j+1}-\mathbf X_j) +t^2\lambda_j(\mathbf D_{j+1}-\mathbf D_j)
 =\sum_{u_A=j}\lambda_{j,A}(2t\Delta_A+t^2)
        =R_j(t)-R_j(0).
\end{align*}
Indeed, both differences are supported on the sets with $u_A=j$, where their respective entries are $\Delta_A$ and $1$.

At the bottom $s_1=0$. At the top $s_{h+1}=-a$, so the last two
terms of \eqref{eq:T-expand} are $2ag_h-a^2v_h$. To compare these
with \eqref{eq:slice-Q}, use
\[
 \lambda_h(\mathbf Z)-g_h=\sum_{u_A=h}\lambda_{h,A}\Delta_A,
 \qquad \sum_A\lambda_{h,A}-v_h=\sum_{u_A=h}\lambda_{h,A}.
\]
It follows that
\[
 2ag_h-a^2v_h-R_h(-a)
 =2a\lambda_h(\mathbf Z)-a^2\sum_A\lambda_{h,A}-R_h(0).
\]
Summing \eqref{eq:T-expand} and subtracting the shifted squares
therefore reproduces \eqref{eq:slice-Q}, with $R_0(s_1)=R_0(0)$.
All $R_j$ are nonnegative.
\end{proof}

\section{Completing the induction}\label{sec:induction}

Suppose Lemma~\ref{lem:quad-ineq} holds in dimension $d$.
On a slice with $w_j>0$ we may apply it to $\mathbf U_j$. In the
following calculation abbreviate $w=w_j$, $G=G_j$, $\beta=\beta_j$.
The square completion from the example becomes
\begin{align}
 T_j&\le\frac{d-1}{d}\frac{G^2}{w}+2\beta G-\beta^2v_j\notag\\
 &=\frac{d}{d+1}\frac{(G+\beta w)^2}{w}
   -\frac{(G-d\beta w)^2}{d(d+1)w}-\beta^2v_j
 \ \le\ \frac{d}{d+1}\frac{M_j^2}{w_j}.\label{eq:dimension}
\end{align}
The coefficient of $G^2/w$ in the second line is
$d/(d+1)-1/(d(d+1))=(d-1)/d$, and the two $\beta^2w$ terms cancel.
This is where the dimension factor changes.

If $h\ge1$ and all slices $1,\ldots,h$ have positive counts, the shifts
\eqref{eq:recurrence} give $M_j=\theta w_j$. Combining
\eqref{eq:shift} and \eqref{eq:dimension} now yields
\begin{equation}\label{eq:positive-bound}
 Q[\mathbf X]\le\frac{d}{d+1}\sum_{j=1}^h\theta^2 w_j
  =\frac{d}{d+1}\frac{\lambda(\mathbf X)^2}{W}.
\end{equation}
This proves the inductive step when all slices at positive heights have positive counts.

To handle a zero
count, we will stop the recurrence before the first division by zero. Define the deficiency
\[
 \delta(f)=\max_{A\subseteq E}\bigl(|A|-f(A)\bigr).
\]
Then $\delta(f)$ is nonnegative, since the empty set has deficiency zero. A positive
lattice point exists exactly when the all-ones vector is in $P(f)$. Thus
$W(f)>0$ if and only if $\delta(f)=0$. The two finite differences
can remain nonzero for one and two further units of deficiency,
respectively.

\begin{lemma}[Deficiency vanishing criterion]\label{lem:deficiency}
Let $f : 2^E \to \Z_{\ge 0}$ be an integral polymatroid rank function.
\begin{enumerate}
  \item If there exists $B \subseteq E$ with $2 \le |B| - f(B)$, then $\lambda_f = 0$.
  \item If there exists $B \subseteq E$ with $3 \le |B| - f(B)$, then $Q_f = 0$.
\end{enumerate}
\end{lemma}

\begin{proof}
Suppose a positive integer vector on $A$ exceeds the bounds of $f|_A$
by at most $\alpha$ on each subset, and one on $E\setminus A$
exceeds those of $f/A$ by at most $\beta$. For the combined vector,
submodularity gives
\begin{align*}
 \mathbf u(C)&\le f(C\cap A)+\alpha+f(A\cup C)-f(A)+\beta\\
             &\le f(C)+\alpha+\beta\qquad(C\subseteq E).
\end{align*}
If $\lambda_{f,A}>0$, the two factors of $\lambda_{f,A}$ supply
such vectors with $(\alpha,\beta)=(1,0)$. Then $|C|\le\mathbf u(C)
\le f(C)+1$ for every $C$, so $\delta(f)\le1$. Likewise, a nonzero
off-diagonal entry $Q_{f,AB}$ with $A\subsetneq B$ gives three blocks
with excesses bounded by $1,1,0$. Applying the preceding estimate
twice gives $\delta(f)\le2$. If all off-diagonal entries vanish,
\eqref{eq:row-sum} forces the diagonal to vanish as well.
\end{proof}

\begin{proof}[Proof of Lemma~\ref{lem:quad-ineq}]
We prove the three assertions together by induction on $n$. For
$n=1$ the only entry of $Q$ is zero by \eqref{eq:row-sum}. Assume
the assertions in dimension $d=n-1\ge1$. In particular every slice
form has at most one positive eigenvalue. This property is preserved
under a linear substitution, since the inverse image of a subspace
of codimension at most one again has codimension at most one.

\smallskip
\noindent\emph{Choice of the slicing coordinate.}
Put $\delta=\delta(f)$. The function $A\mapsto |A|-f(A)$ is
supermodular. If $\delta>0$, choose $p$ in its unique smallest
maximizer $A_*$, which is nonempty by Lemma~\ref{lem:supermod-max}.
Thus every maximizer contains $p$. If $\delta=0$, take any $p$.
Use the notation of Section~\ref{sec:slicing}.

First suppose $h=0$. Then $W=0$ and \eqref{eq:slice-W-lam} gives
$\lambda(\mathbf X)=a w_0$. Since every $u_A=0$, \eqref{eq:slice-Q}
becomes
\[
 Q[\mathbf X]=2a g_0-R_0(-a).
\]
If $w_0>0$, then $a=0$ on $\ker\lambda$, proving statement \eqref{itm:W-zero-lambda-not-zero}.
If $w_0=0$, the same hyperplane $a=0$ still gives $Q\le0$, proving statement
\eqref{itm:W-zero-lambda-zero} by Lemma~\ref{lem:signature}. Henceforth $h\ge1$.

\smallskip
\noindent\emph{Deficiency at least two.}
Suppose $\delta\ge2$. Then $W=0$ and $\lambda=0$.
For $B=A_*\setminus\{p\}$ and $j\ge1$ we have
\[
 f_j(B)\le f(A_*)-j=|B|+1-\delta-j .
\]
Lemma~\ref{lem:deficiency} gives $\lambda_j=0$ for $j\ge1$ and
$Q_j=0$ for $j\ge2$. Thus \eqref{eq:slice-Q} implies
$Q[\mathbf X]\le Q_1[\mathbf X_1]$. The right side is nonpositive
on a subspace of codimension at most one by induction and the linearity
of $\mathbf X\mapsto\mathbf X_1$. This proves statement~\eqref{itm:W-zero-lambda-zero}.

\smallskip
\noindent\emph{Deficiency zero or one.}
For $\delta\le1$, every $B\subseteq F$ satisfies $f(B)\ge|B|$.
Indeed, if $\delta=1$ any set violating this inequality would maximize
the deficiency and contain $p$. Thus $w_0>0$ and
$\lambda(\mathbf L_p)=w_0>0$ by Lemma~\ref{lem:coord-dir}.
For statement~\eqref{itm:W-positive}, take any $\mathbf X$ and set $\theta=\lambda(\mathbf X)/W$.
For statement~\eqref{itm:W-zero-lambda-not-zero}, take $\mathbf X\in\ker\lambda$ and set $\theta=0$.
In both cases $\theta W=\lambda(\mathbf X)$.

Since the slices are nested, there is a largest $m$ with $w_m>0$,
where $0\le m\le h$. Start at $s_1=0$ and use \eqref{eq:recurrence}
only for $1\le j\le m$. We have
\begin{equation}\label{eq:stop}
 M_j=\theta w_j\ (1\le j\le m),\qquad
 \sum_{j=1}^m g_j-s_{m+1}w_m=\theta W=\lambda(\mathbf X).
\end{equation}
When $m=0$ the sum is empty and $s_{m+1}=s_1=0$.
If $m=h$, then \eqref{eq:stop} and
\eqref{eq:slice-W-lam} give
$s_{h+1}w_h=-aw_h$. Since $w_h>0$, we have $s_{h+1}=-a$, and \eqref{eq:positive-bound} proves
statement~\eqref{itm:W-positive}.

\smallskip
\noindent\emph{The first zero slice.}
Suppose $m<h$. Choose $B\subseteq F$ with $f_{m+1}(B)<|B|$.
Since $f(B)\ge|B|$, the active bound must be $f(Bp)-(m+1)$,
and it drops by one at each subsequent step. Consequently
\[
 f_j(B)\le |B|-1-(j-m-1)\quad(j\ge m+1).
\]
By Lemma~\ref{lem:deficiency}, $\lambda_j=0$ for $j\ge m+2$ and
$Q_j=0$ for $j\ge m+3$. Also $w_h=0$. Comparing
\eqref{eq:slice-W-lam} with \eqref{eq:stop} gives
\[
 g_{m+1}+s_{m+1}w_m=0.
\]
As $v_{m+1}=w_m>0$, this says exactly that $G_{m+1}=0$, while
$\lambda_{m+1}(\mathbf D_{m+1})=w_m>0$.
Statement~\eqref{itm:W-zero-lambda-not-zero} of the induction hypothesis applies to $\mathbf U_{m+1}$.
Thus $T_{m+1}=Q_{m+1}[\mathbf U_{m+1}]-\beta_{m+1}^2w_m\le0$
for every choice of the next shift.

\smallskip
\noindent\emph{The second zero slice.}
If $j=m+2\le h$, then $G_j=v_j=0$, so $T_j=Q_j[\mathbf U_j]$.
Here $\lambda_j=0$ and \eqref{eq:adjacent} gives
\[
 Q_j[\mathbf D_j]=\lambda_{j-1}(\mathbf D_j)
 \ge\lambda_{j-1}(\mathbf D_{j-1})=w_m>0 .
\]
The inequality follows from $\mathbf D_j\ge\mathbf D_{j-1}$
entrywise and the nonnegative coefficients of $\lambda_{j-1}$.
We are free to choose
\[
 s_j=-\frac{Q_j(\mathbf X_j,\mathbf D_j)}{Q_j[\mathbf D_j]} .
\]
This makes $Q_j(\mathbf U_j,\mathbf D_j)=0$. Statement~\eqref{itm:W-zero-lambda-zero} in dimension
$d$ and Lemma~\ref{lem:signature}~\eqref{itm:eigenvalue-orthogonal-complement} imply $T_j\le0$.

All later $T_j$ vanish. Set any unused interior shifts to zero and
$s_{h+1}=-a$. The shift identity and \eqref{eq:dimension} give
\[
 Q[\mathbf X]\le\sum_{j=1}^m T_j
 \le\frac{d}{d+1}\sum_{j=1}^m\theta^2w_j
 =\frac{n-1}{n}\theta^2W.
\]
For $W>0$ this proves statement~\eqref{itm:W-positive}. For $W=0$ it proves statement~\eqref{itm:W-zero-lambda-not-zero} on $\ker\lambda$.
This completes the induction.
\end{proof}

\section{Proving the main results}\label{sec:main-proof}
We are now ready to prove Theorem~\ref{thm:main} and Corollary~\ref{cor:conj12}. 

\begin{proof}[Proof of Theorem~\ref{thm:main}]
The statement is immediate for $n\le1$. Now suppose that $n\ge2$. Then, the set $\supp(H_f)$ is M-convex by
Lemma~\ref{lem:m-convex}.  Since each $z_i$ occurs with degree
at most one, a derivative of order $n-2$ either vanishes or equals
$\partial_t^{|U|-2}H_{f|_U}$ for some $U\subseteq E$ with $|U|\ge2$.
It thus suffices to verify the Hessian condition for
$\partial_t^{n-2}H_f$ for an arbitrary rank function $f$.

For $\mathbf x\in\R^E$, let
$\mathbf X=\sum_{i\in E}x_i\mathbf L_i\in V_E$,
where $\mathbf L_i$ is the coordinate direction
defined in~\eqref{eq:coordinate-directions}.
By Lemma~\ref{lem:coord-dir},
\[
\lambda(\mathbf X)=\ell(\mathbf x)
\qquad\text{and}\qquad
Q[\mathbf X]=q(\mathbf x).
\]
By~\eqref{eq:phi}, we have
\[
 \Phi(y,\mathbf x)
 =n(n-1)Wy^2+2(n-1)y\,\lambda(\mathbf X)+Q[\mathbf X],
\]
where $\Phi(y,\mathbf{x})$ is the quadratic form associated to the normalized Hessian matrix $\frac{1}{(n-2)!}\nabla^2\partial_t^{n-2}H_f$. If $W>0$, then Lemma~\ref{lem:quad-ineq}~\eqref{itm:W-positive}  
gives
\[
q(\mathbf x)\leq \frac{n-1}{nW}\ell(\mathbf x)^2
 \qquad\text{for all }\mathbf x\in\R^E.
\]
Thus, by Lemma~\ref{lem:W-positive-at-most-one-positive-eigenvalue}, the Hessian matrix $\nabla^2\partial_t^{n-2}H_f$ has at most one positive eigenvalue. If $W=0$ and $\lambda\ne0$, Lemma~\ref{lem:quad-ineq}~\eqref{itm:W-zero-lambda-not-zero} gives $\Phi(y,\mathbf{x})\le 0$ whenever
$\lambda(\mathbf X)= \ell(\mathbf{x})=0$. Thus $\Phi(y,\mathbf{x})\le 0$ on the subspace $U := \{(y,\mathbf{x}) \in \R^{\{0\}\cup E}: \ell(\mathbf{x}) = 0\}$ of codimension at most one in $\R^{\{0\}\cup E}$. By Lemma~\ref{lem:signature}~\eqref{itm:codim-1-eigenvalue}, the Hessian matrix $\nabla^2\partial_t^{n-2}H_f$ has at most one positive eigenvalue.
Lastly, if both $W$ and $\lambda$ vanish, then $\Phi(y,\mathbf{x}) = Q[\mathbf{X}]$. Thus, $\Phi$ is a linear pullback
of $Q$, i.e., there exists a matrix $A$ such that $\Phi = A^TQA$. Consequently, Lemma~\ref{lem:quad-ineq}~\eqref{itm:W-zero-lambda-zero} and Lemma~\ref{lem:pull-back-eigenvalues} imply that the Hessian matrix $\nabla^2\partial_t^{n-2}H_f$ has at most one positive eigenvalue. Therefore, in every case, the Hessian matrix $\nabla^2\partial_t^{n-2}H_f$ has at most one positive eigenvalue. This proves that $H_f$ is Lorentzian.
\end{proof}

\begin{proof}[Proof of Corollary~\ref{cor:conj12}]
Specializing all the variables $z_i$ to a common
variable $s$ gives
\[
K(t,s):=H_f(t,s,\ldots,s)
=\sum_{k=0}^n c_k t^k s^{n-k},\]
where $c_0,\dots,c_n$ are the coefficients of the
support enumerator $F_f$. By Theorem~\ref{thm:main} and Lemma~\ref{lem:BH-props}\eqref{itm:Lorentzian-preservation},
$K$ is Lorentzian. It then follows from
Lemma~\ref{lem:BH-props}\eqref{itm:Lorentzian-degree-2} that the coefficient sequence $(c_0,\dots,c_n)$ has no internal zeros and satisfies
\begin{equation}\label{eq:ulc-n}
        \left( \frac{c_k}{\binom{n}{k}} \right)^2 \ge \frac{c_{k+1}}{\binom{n}{k+1}} \frac{c_{k-1}}{\binom{n}{k-1}}
    \end{equation}
    for all $1 \le k \le n - 1$.

    Finally, for $1 \le k \le n - 1$, inequality \eqref{eq:ulc-n} gives
    \[
        c_k^2 \ge \frac{\binom{n}{k}^2}{\binom{n}{k+1}\binom{n}{k-1}} c_{k+1} c_{k-1} = \frac{k + 1}{k} \cdot \frac{n - k + 1}{n - k}\, c_{k+1} c_{k-1} \ge c_{k+1} c_{k-1}.
    \]
    Hence $(c_0, c_1, \dots, c_n)$ is log-concave. Moreover, since $c_0=1$ and the sequence has no internal zeros, there exists $0 \le r \le n$ such that $c_k > 0$ for $0 \le k \le r$ and $c_k = 0$ for $r < k \le n$. Log-concavity on the positive prefix implies $\frac{c_1}{c_0} \ge \frac{c_2}{c_1} \ge \cdots \ge \frac{c_r}{c_{r-1}}$ (when $r \ge 1$). Thus $(c_0, c_1, \dots, c_n)$ is unimodal.
\end{proof}

\section*{AI disclosure}
We used ChatGPT (GPT-6.3 Astra) to assist in developing the finite-difference arguments in Lemma~\ref{lem:unit-increment}, the quadratic inequalities in Lemma~\ref{lem:quad-ineq}, and the shift arguments in Lemma~\ref{lem:shift}, as well as in working through the examples. We independently verified all results, rewrote and reorganized the entire output of the AI model, and take full responsibility for the content of the manuscript.

\bibliographystyle{abbrv}
\bibliography{BibContainer}

@article{BH20,
  author    = {Br{\"a}nd{\'e}n, Petter and Huh, June},
  title     = {Lorentzian Polynomials},
  journal   = {Annals of Mathematics},
  volume    = {192},
  number    = {3},
  pages     = {821--891},
  year      = {2020},
  doi       = {10.4007/annals.2020.192.3.4},
  eprint    = {1902.03719},
  archivePrefix = {arXiv},
  primaryClass = {math.CO}
}

@article{RohrleUlirsch2026,
  author  = {Felix R{\"o}hrle and Martin Ulirsch},
  title   = {Logarithmic Concavity of Bimatroids},
  journal = {Annals of Combinatorics},
  volume  = {30},
  pages   = {501--523},
  year    = {2026},
  doi     = {10.1007/s00026-025-00780-z}
}

@misc{DLHTW26,
  author  = {Ziyi Dai and Qilin Hou and Zhiyuan Liu and Warut Thawinrak and Hongyu Wang},
  title   = {Counting Lattice Points in {M}inkowski Sums of Cross Polytopes},
  howpublished = {Preprint, arXiv:2608.16037},
  journal = {arXiv preprint arXiv:2608.16037},
  year    = {2026},
  eprint  = {2608.16037},
  archivePrefix = {arXiv},
  primaryClass  = {math.CO}
}

@article{KalmanPostnikov2017,
  author  = {K{\'a}lm{\'a}n, Tam{\'a}s and Postnikov, Alexander},
  title   = {Root polytopes, {T}utte polynomials, and a duality theorem for bipartite graphs},
  journal = {Proceedings of the London Mathematical Society},
  volume  = {114},
  number  = {3},
  pages   = {561--588},
  year    = {2017},
  doi     = {10.1112/plms.12015}
}

@book{Fuj05,
    author    = {Fujishige, Satoru},
    title     = {Submodular Functions and Optimization},
    edition   = {2nd},
    series    = {Annals of Discrete Mathematics},
    volume    = {58},
    publisher = {Elsevier},
    address   = {Amsterdam},
    year      = {2005},
    isbn      = {978-0-444-52086-9}
}

@book {Wel76,
    AUTHOR = {Welsh, D. J. A.},
     TITLE = {Matroid theory},
    SERIES = {L. M. S. Monographs, No. 8},
 PUBLISHER = {Academic Press [Harcourt Brace Jovanovich, Publishers],
              London-New York},
      YEAR = {1976},
     PAGES = {xi+433},
   MRCLASS = {05B35},
  MRNUMBER = {427112},
MRREVIEWER = {W.\ T.\ Tutte},
}

@article {ALOV24,
    AUTHOR = {Anari, Nima and Liu, Kuikui and Oveis Gharan, Shayan and
              Vinzant, Cynthia},
     TITLE = {Log-concave polynomials {III}: {M}ason's ultra-log-concavity
              conjecture for independent sets of matroids},
   JOURNAL = {Proc. Amer. Math. Soc.},
  FJOURNAL = {Proceedings of the American Mathematical Society},
    VOLUME = {152},
      YEAR = {2024},
    NUMBER = {5},
     PAGES = {1969--1981},
      ISSN = {0002-9939,1088-6826},
   MRCLASS = {05B35 (05A20 52A41)},
  MRNUMBER = {4728467},
       DOI = {10.1090/proc/16724},
       URL = {https://doi.org/10.1090/proc/16724},
}

@inproceedings {Mas72,
    AUTHOR = {Mason, J. H.},
     TITLE = {Matroids: unimodal conjectures and {M}otzkin's theorem},
 BOOKTITLE = {Combinatorics ({P}roc. {C}onf. {C}ombinatorial {M}ath.,
              {M}ath. {I}nst., {O}xford, 1972)},
     PAGES = {207--220},
 PUBLISHER = {Inst. Math. Appl., Southend-on-Sea},
      YEAR = {1972},
   MRCLASS = {05B35},
  MRNUMBER = {349445},
MRREVIEWER = {W.\ Dorfler},
}

@article {HerzogHibi2024,
    AUTHOR = {Herzog, J\"{u}rgen and Hibi, Takayuki},
     TITLE = {Reflexive polytopes and discrete polymatroids},
   JOURNAL = {J. Comb.},
  FJOURNAL = {Journal of Combinatorics},
    VOLUME = {15},
      YEAR = {2024},
    NUMBER = {4},
     PAGES = {529--535},
      ISSN = {2156-3527,2150-959X},
   MRCLASS = {52B40 (05E40)},
  MRNUMBER = {4835103},
MRREVIEWER = {Kenji\ Kashiwabara},
       DOI = {10.4310/joc.240907004719},
       URL = {https://doi.org/10.4310/joc.240907004719},
}

@book{HJ13,
  author    = {Horn, Roger A. and Johnson, Charles R.},
  title     = {Matrix Analysis},
  edition   = {2nd},
  publisher = {Cambridge University Press},
  address   = {Cambridge},
  year      = {2013}
}

@misc{Tha26,
  author        = {Thawinrak, Warut},
  title         = {On Support Enumerators of Polymatroids},
  howpublished = {Preprint, arXiv:2611.35499},
  journal       = {arXiv preprint arXiv:2611.35499},
  year          = {2026},
  eprint        = {2611.35499},
  archivePrefix = {arXiv}
}

@book{Meyer2000,
  author    = {Meyer, Carl D.},
  title     = {Matrix Analysis and Applied Linear Algebra},
  publisher = {Society for Industrial and Applied Mathematics},
  address   = {Philadelphia},
  year      = {2000}
}

@article{ArdilaMantillaEtAl2026,
  author  = {Ardila-Mantilla, Federico and
             Cristancho, Sergio and
             Denham, Graham and
             Eur, Christopher and
             Huh, June and
             Wang, Botong},
  title   = {Tree Metrics and Log-Concavity for Matroids},
  journal = {Proceedings of the London Mathematical Society},
  volume  = {133},
  number  = {3},
  year    = {2026},
  pages   = {e70197},
  doi     = {10.1112/plms.70197},
  eprint  = {2601.02547},
  archivePrefix = {arXiv},
  primaryClass  = {math.CO}
}

@article{ChanPak2024,
  author  = {Chan, Swee Hong and Pak, Igor},
  title   = {Log-Concave Poset Inequalities},
  journal = {Journal of the Association for Mathematical Research},
  volume  = {2},
  number  = {1},
  pages   = {53--153},
  year    = {2024}
}

@inproceedings{Edm70,
  author    = {Edmonds, Jack},
  title     = {Submodular functions, matroids, and certain polyhedra},
  booktitle = {Combinatorial Structures and Their Applications},
  publisher = {Gordon and Breach},
  address   = {New York},
  pages     = {69--87},
  year      = {1970}
}

@article{Stanley89,
  author  = {Stanley, Richard P.},
  title   = {Log-concave and unimodal sequences in algebra,
             combinatorics, and geometry},
  journal = {Ann. New York Acad. Sci.},
  volume  = {576},
  pages   = {500--535},
  year    = {1989}
}

@article{AHK18,
  author  = {Adiprasito, Karim and Huh, June and Katz, Eric},
  title   = {{H}odge theory for combinatorial geometries},
  journal = {Ann. of Math. (2)},
  volume  = {188},
  number  = {2},
  pages   = {381--452},
  year    = {2018}
}

@book{Mur03,
  author    = {Murota, Kazuo},
  title     = {Discrete Convex Analysis},
  series    = {SIAM Monographs on Discrete Mathematics
               and Applications},
  volume    = {10},
  publisher = {Society for Industrial and Applied Mathematics},
  address   = {Philadelphia, PA},
  year      = {2003}
}

@article{Kung1978,
  author  = {Kung, Joseph P. S.},
  title   = {Bimatroids and Invariants},
  journal = {Advances in Mathematics},
  volume  = {30},
  number  = {3},
  pages   = {238--249},
  year    = {1978},
  doi     = {10.1016/0001-8708(78)90038-5}
}

\end{document}